\documentclass[12pt]{amsart}
\usepackage{graphics,wrapfig, graphicx, mathrsfs,xcolor}
\usepackage{mathtools}
\usepackage{amssymb,amscd,graphicx,xcolor,subfig,tikz}
\usepackage{graphics}
\usepackage{indentfirst}
\usepackage{bm, enumerate,xcolor}
\usepackage[dvips]{epsfig}
\usepackage{latexsym}
\usepackage{float}
\usepackage[colorlinks]{hyperref}
\AtBeginDocument{
   \hypersetup{
    linkcolor=blue,
    citecolor=blue,
 }
}

\usepackage{amsmath}
\usepackage{amssymb}
\usepackage[applemac]{inputenc}
\usepackage[T1]{fontenc}
\newtheorem{lemma}{Lemma}[section]
\newtheorem{theorem}{Theorem}[section]
\newtheorem{corollary}{Corollary}[section]

\newtheorem{definition}{Definition}[section]

\numberwithin{equation}{section} \numberwithin{theorem}{section}
\numberwithin{example}{section} \numberwithin{remark}{section}
\numberwithin{figure}{section} \numberwithin{algorithm}{section}
\mathtoolsset{showonlyrefs}

\title[BHP for a mixed order equations]{Boundary Harnack principle for a mixed order elliptic equation in a Lipschitz epigraph}

\author{Jingqi Liang}
\address{School of Mathematics, Hohai University, Nanjing 210098, China}\email{liangjq2025@hhu.edu.cn}
\author{Chilin Zhang}
\address{School of Mathematical Sciences, Fudan University, Shanghai 200433, China}\email{zhangchilin@fudan.edu.cn}

\begin{document}

\begin{abstract}
    In this paper, we investigate the boundary behavior of a positive solution to the mixed local and nonlocal elliptic equation
    \begin{equation*}
        (-\Delta)^{s}u-\Delta u=0
    \end{equation*}
    in a Lipschitz epigraph.
    
    Under the assumption that the slope of the Lipschitz graph is uniformly strictly less than $\frac{1}{\sqrt{n-1}}$, we obtain a boundary Harnack principle for the solution $u$, asserting that $u$ is comparable to a positive harmonic function near the boundary.

    We also show that the slope constraint threshold $\frac{1}{\sqrt{n-1}}$ is \textbf{Sharp} by analyzing an example when the Lipschitz epigraph is $\big\{x_{n}>\frac{1}{\sqrt{n-1}}|x'|\big\}$.
\end{abstract}
\maketitle
2020 {\bf MSC.} 35R11, 35B65, 35B40.
\section{Introduction}
The boundary Harnack principle (BHP) was initially studied by Kemper in \cite{K72}, which states that two positive harmonic functions vanishing on the same Lipschitz boundary are comparable. This provides a new perspective in studying the boundary regularity.

The main assumption is that two functions $u,v>0$ are defined in the same epigraph, and the basic domains to be considered are given as follows.
\begin{definition}
    Let $g(x'):\mathbb{R}^{n-1}\to\mathbb{R}$ be a Lipschitz function. For every $R>0$, we let
    \begin{align*}
        \mathcal{C}_{R}=&\{x=(x',x_{n}):\ |x'|<R,\ g(x')-R<x_{n}<g(x')+R\},\\
        \mathcal{C}_{R}^{+}=&\{x=(x',x_{n}):\ |x'|<R,\ g(x')<x_{n}<g(x')+R\},\\
        \mathcal{C}_{R}^{-}=&\{x=(x',x_{n}):\ |x'|<R,\ g(x')-R<x_{n}<g(x')\}.
    \end{align*}
    be the full and upper/lower half cylinder of scale $R$, respectively.
\end{definition}
The classical BHP is stated as follows:
\begin{theorem}[Kemper \cite{K72}]\label{thm. classical BHP}
    Let $L=[g(x')]_{C^{0,1}(B_{2R}')}<\infty$, and let $u,v>0$ be two harmonic functions in $\mathcal{C}_{2R}^{+}$ that vanish on $\Gamma=\{x_{n}=g(x')\}$. If we know that $u(R\vec{e}_{n})=v(R\vec{e}_{n})=1$, then there exist two constants $C=C(n,L)$ and $\alpha=\alpha(n,L)$, such that
    \begin{equation*}
        C^{-1}\leq\frac{u}{v}\leq C\quad\mbox{in }\mathcal{C}_{R}^{+},\quad\mbox{and }R^{\alpha}\Big[\frac{u}{v}\Big]_{C^{\alpha}(\mathcal{C}_{R}^{+})}\leq C.
    \end{equation*}
\end{theorem}

Numerous extensions and deeper investigations have followed since then. See for example: \cite{CFMS81} (divergence equations), \cite{FGMS88} (non-divergence equations), \cite{DS25} (equations with lower order terms), \cite{AS19,RT21} (equations with right-hand sides), \cite{GLZ26} (semilinear singular equations), \cite{B97,JK10} (fractional or $p$-Laplacian), \cite{BB91,BB94,JK82} (for H\"older or NTA domains).

We intend to study the BHP for classical solutions (i.e. continuous in $\mathcal{C}_{2R}$) to the following mixed local and nonlocal equation:
\begin{equation}\label{eq. mixed harmonic}
    \left\{\begin{aligned}
        &(-\Delta)^{s}u-\Delta u=0\mbox{ and }u>0\quad\mbox{in }\mathcal{C}_{2R}^{+},\\
        &u\equiv0\mbox{ in }\mathcal{C}_{2R}^{-},\quad u\geq0\mbox{ in }\mathbb{R}^{n},\quad u\in C_{\text{loc}}^{1,1}(\mathcal{C}_{2R}^{+})\cap\mathcal{L}_{2s}(\mathbb{R}^{n}).
    \end{aligned}\right.
\end{equation}
A successful trial was obtained in \cite{CKSV12} when the domain is of $C^{1,1}$ regularity, in which the authors showed that the solutions must grow linearly near the boundary. More accurate boundary estimates were obtained recently in \cite{SVWZ22,SVWZ25}. From these analysis, the local operator $-\Delta$ plays the dominant role on the microscopic scale, while $(-\Delta)^{s}$ serves as a perturbation term. Moreover, as harmonic solutions also grow linearly in a $C^{1,1}$ epigraph, we see that solutions to \eqref{eq. mixed harmonic} in $C^{1,1}$ domains are comparable to harmonic functions.

Naturally, we would like to ask whether solutions to \eqref{eq. mixed harmonic} are also comparable to harmonic functions in a merely Lipschitz epigraph. For this purpose, we fix a harmonic function $H(x)$ (continuous in $\mathcal{C}_{2R}$) satisfying the following equation:
\begin{equation}\label{eq. fixed harmonic H}
    \left\{\begin{aligned}
        &\Delta H=0\mbox{ and }H>0&\mbox{in }&\mathcal{C}_{2R}^{+},\\
        &H\equiv0&\mbox{in }&\mathcal{C}_{2R}^{-}.
    \end{aligned}\right.
\end{equation}
Our goal is to compare the solution $u$ to \eqref{eq. mixed harmonic} with the harmonic function $H$ solving \eqref{eq. fixed harmonic H}.

Naively, one should expect that $\displaystyle\frac{u}{H}(x)$ converges to a nonzero constant as $x\to0$. However, this is not the case. We need to add an additional assumption
\begin{equation}\label{eq. critical slope assumption}
    L:=[g]_{C^{0,1}(B'_{2R})}<\frac{1}{\sqrt{n-1}}.
\end{equation}
to get our main result below:
\begin{theorem}[BHP for mixed order equations]\label{thm. main result}
    Let the dimension be $n\geq2$. Let $0<R\leq1$ be arbitrary, and assume that \eqref{eq. critical slope assumption} holds. Assume that $u\in C(\mathcal{C}_{2R})$ satisfies \eqref{eq. mixed harmonic} and $H\in C(\mathcal{C}_{2R})$ satisfies \eqref{eq. fixed harmonic H} in the classical sense, respectively. If we further know $u(R\vec{e}_{n})=H(R\vec{e}_{n})=1$, then there exist $C,\mu$ depending only on $(n,L,s)$ such that 
    \begin{equation}\label{eq. main estimate}
        C^{-1}\leq\frac{u}{H}\leq C\quad\mbox{in }\mathcal{C}_{R}^{+},\quad\mbox{and }R^{\mu}\Big[\frac{u}{H}\Big]_{C^{\mu}(\mathcal{C}_{R}^{+})}\leq C.
    \end{equation}
\end{theorem}

Surprisingly, we find that the assumption \eqref{eq. critical slope assumption} is \textbf{Sharp}! In other words, $\displaystyle\frac{1}{\sqrt{n-1}}$ is the \textbf{Critical} slope threshold. To see this, we provide the following example:
\begin{theorem}[Example for the slope threshold]\label{thm. counterexample}
    Let $g(x')=K|x'|$ with $K=\displaystyle\frac{1}{\sqrt{n-1}}$, and let $R=1$. Let $u$ be a solution to \eqref{eq. mixed harmonic}, and let $H=(n-1)\cdot x_{n}^{2}-|x'|^{2}$ be a homogeneous solution to \eqref{eq. fixed harmonic H}. Then, the estimate \eqref{eq. main estimate} fails for all $(C,\mu)$.
\end{theorem}

This result somehow explains why we have not seen any extension of \cite{CKSV12} (BHP for the mixed order equation) from $C^{1,1}$ domains to $C^{0,1}$ domains. Particularly, when $n\gg1$, the slope threshold $\displaystyle\frac{1}{\sqrt{n-1}}$ is approaching zero, meaning that $g$ is ``almost $C^{1,1}$''.

The key idea to prove Theorem~\ref{thm. main result} is to treat the classical BHP (Theorem~\ref{thm. classical BHP}) as the model estimate and to treat the mixed order problem \eqref{eq. mixed harmonic} as a perturbation problem of the purely local problem \eqref{eq. fixed harmonic H}. Then, using a Schauder estimate argument similar to \cite{DS25,GLZ26} gives that the solution to \eqref{eq. mixed harmonic} can be approximated with a sequence $a_{k}H$ in $\mathcal{C}_{r_{k}}^{+}$. In fact, what follows is a pointwise version of Theorem~\ref{thm. main result}:
\begin{theorem}[Schauder estimate]\label{thm. pointwise Schauder}
    Let the dimension be $n\geq2$. Let $0<R\leq1$ be arbitrary, and let $L:=[g]_{C^{0,1}(B'_{2R})}<\infty$. Assume that $u\in C(\mathcal{C}_{2R})$ satisfies \eqref{eq. mixed harmonic} and $H\in C(\mathcal{C}_{2R})$ satisfies \eqref{eq. fixed harmonic H} in the classical sense, respectively. Furthermore, we assume that there exist $K>0$ and $\beta<2$ such that
    \begin{equation}\label{eq. growth rate of H is 1.9}
        \frac{H(t_{1}\vec{e}_{n})}{H(t_{2}\vec{e}_{n})}\geq K\cdot\big(\frac{t_{1}}{t_{2}}\big)^{\beta},\quad\mbox{for all }0<t_{1}<t_{2}\leq R.
    \end{equation}
    If $u(R\vec{e}_{n})=H(R\vec{e}_{n})=1$, then there exist $C,\mu$ depending only on $(n,L,s,K,\beta)$ such that
    \begin{equation*}
        \|u-aH\|_{L^{2}(\mathcal{C}_{r}^{+})}\leq C\cdot\big(\frac{r}{R}\big)^{\mu}\|H\|_{L^{2}(\mathcal{C}_{r}^{+})},\quad\mbox{for all }r\leq R.
    \end{equation*}
    Here, $C^{-1}\leq a\leq C$ depends on $u$ and $H$.
\end{theorem}

We briefly outline the idea of the proof. Following the perturbative strategy of \cite{DS25,GLZ26}, we construct harmonic replacements at radii $r_{k}=\rho^{k}R$ and coefficients $a_k$ such that $a_{k}H$ approximates $u$ in the $L^{2}$-average sense. Caccioppoli estimates, control of nonlocal tails, together with the sub-quadratic growth of $H$, yield the convergence of $a_k$ and a quantitative approximation rate.

The non-degeneracy of the coefficient sequence $a_{k}$ is not an automatic consequence of the decay of the approximation error (which is the key difference with \cite{DS25}). Instead, a second family of harmonic replacements ensures that the limiting coefficient is strictly positive.

Finally, De Giorgi and interior H\"older estimates upgrade the $L^2$-average error control to the H\"older control of $u/H$. The critical-cone example given at last establishes the sharpness of the slope threshold $\displaystyle\frac{1}{\sqrt{n-1}}$.

The paper is organized as follows:
\begin{itemize}
    \item In Section~\ref{sec. Harnack principles for harmonic functions} and Section~\ref{sec. Harnack principles for mixed order harmonic functions}, we review various Harnack principles for harmonic functions and for mixed order harmonic functions.
    \item In Section~\ref{sec. Energy estimates in Sobolev spaces}, we establish basic energy estimates and the Hardy inequality.
    \item In Section~\ref{sec. Schauder estimate}, we approximate the solution $u$ to \eqref{eq. mixed harmonic} using a family of harmonic functions, see \eqref{eq. Dirichlet problem}. Then in Section~\ref{sec. non-degeneracy}, we prove the non-degeneracy of the approximation family in Section~\ref{sec. Schauder estimate} by studying another Dirichlet problem \eqref{eq. Dirichlet problem another}.
    \item In Section~\ref{sec. Proof of main results}, by applying the interior Schauder estimate, we improve the regularity of the ratio $u/H$ from $L^{2}$-average sense to the $C^{\mu}$ sense.
    \item In Section~\ref{sec. counterexample for the critical slope}, we analyze an example in the critical cone and prove Theorem~\ref{thm. counterexample}.
\end{itemize}

\section{Harnack principles for harmonic functions}\label{sec. Harnack principles for harmonic functions}
In this section, we present a number of Harnack principles for harmonic functions that will be useful in the proof of Theorem~\ref{thm. main result}.
\subsection{An alternative form of the classical BHP}
The following is a simple corollary of Kemper's classical BHP (Theorem~\ref{thm. classical BHP}).
\begin{corollary}\label{cor. L2 BHP}
    Let $[g(x')]_{C^{0,1}(B_{2R}')}\leq L$ and let $H(X)$ be given in \eqref{eq. fixed harmonic H}. For every $r\leq R/8$, assume that $v\in C(\mathcal{C}_{2r})$ satisfies
    \begin{equation*}
        \left\{\begin{aligned}
            &\Delta v=0\mbox{ and }v\mbox{ is allowed to change sign}&\mbox{in }&\mathcal{C}_{2r}^{+},\\
            &v\equiv0&\mbox{in }&\mathcal{C}_{2r}^{-}.
        \end{aligned}\right.
    \end{equation*}
    Then, there exist two constants $C=C(n,L)$ and $\alpha=\alpha(n,L)$, such that
    \begin{equation*}
        \Big\|\frac{v}{H}\Big\|_{L^{\infty}(\mathcal{C}_{r}^{+})}+r^{\alpha}\Big[\frac{v}{H}\Big]_{C^{\alpha}(\mathcal{C}_{r}^{+})}\leq C\cdot\frac{\|v\|_{L^{2}(\mathcal{C}_{2r}^{+})}}{\|H\|_{L^{2}(\mathcal{C}_{8r}^{+})}}.
    \end{equation*}
\end{corollary}
\begin{proof}
    Applying the De Giorgi estimate to $v_{\pm}=\max\{\pm v,0\}$, which are both sub-harmonic in $\mathcal{C}_{2r}$, yields that
    \begin{equation*}
        \|v_{\pm}\|_{L^{\infty}(\mathcal{C}_{3r/2})}\leq Cr^{-\frac{n}{2}}\|v_{\pm}\|_{L^{2}(\mathcal{C}_{2r})}=Cr^{-\frac{n}{2}}\|v_{\pm}\|_{L^{2}(\mathcal{C}_{2r}^{+})}\leq Cr^{-\frac{n}{2}}\|v\|_{L^{2}(\mathcal{C}_{2r}^{+})}.
    \end{equation*}
    Then, one can decompose $v=h_{+}-h_{-}$, where $h_{\pm}\geq0$ satisfies
    \begin{equation*}
        \left\{\begin{aligned}
            &\Delta h_{\pm}=0&\mbox{in }&\mathcal{C}_{3r/2}^{+},\\
            &h_{\pm}=v_{\pm}&\mbox{on }&\partial(\mathcal{C}_{3r/2}^{+}).
        \end{aligned}\right.
    \end{equation*}
    Clearly, one has $h_{\pm}\geq0$ in $\mathcal{C}_{3r/2}^{+}$, $h_{\pm}=0$ on $\Gamma=\{x_{n}=g(x')\}$, and
    \begin{equation*}
        h_{\pm}(r\vec{e}_{n})\leq\|h_{\pm}\|_{L^{\infty}(\mathcal{C}_{3r/2}^{+})}\leq\|v_{\pm}\|_{L^{\infty}(\mathcal{C}_{3r/2}^{+})}\leq Cr^{-\frac{n}{2}}\|v\|_{L^{2}(\mathcal{C}_{2r}^{+})}.
    \end{equation*}
    Using Theorem~\ref{thm. classical BHP} and applying the triangle inequality to $\displaystyle\frac{v}{H}=\frac{h_{+}}{H}-\frac{h_{-}}{H}$ gives
    \begin{equation*}
        \Big\|\frac{v}{H}\Big\|_{L^{\infty}(\mathcal{C}_{r}^{+})}+r^{\alpha}\Big[\frac{v}{H}\Big]_{C^{\alpha}(\mathcal{C}_{r}^{+})}\leq C\cdot\frac{r^{-\frac{n}{2}}\|v\|_{L^{2}(\mathcal{C}_{2r})}}{H(r\vec{e}_{n})}.
    \end{equation*}
    Therefore, it remains to estimate $H(r\vec{e}_{n})$ from below. On the other hand, using the method of \cite[Proof of Theorem 1.1, Step 2]{DS20} and that $H$ is defined in $\mathcal{C}_{16r}$, one has that
    \begin{equation}\label{eq. idea of DS20}
        H(r\vec{e}_{n})\geq cr^{-\frac{n}{\epsilon}}\Big(\int_{\mathcal{C}_{12r}}H^{\epsilon}\Big)^{1/\epsilon}\geq c\|H\|_{L^{\infty}(\mathcal{C}_{8r})}\geq cr^{-\frac{n}{2}}\|H\|_{L^{2}(\mathcal{C}_{8r})}.
    \end{equation}
    This completes the proof of Corollary~\ref{cor. L2 BHP}.
\end{proof}

\subsection{On harmonic functions with sub-quadratic growth}
First, we would like to mention the following implication of \cite{DS20}.
\begin{lemma}\label{lem. equivalence in upper cylinder purely harmonic}
    Let $r\leq1$ be arbitrary. Assume that $h$ satisfies
    \begin{equation*}
        \left\{\begin{aligned}
            &\Delta h=0\mbox{ and }h>0&\mbox{in }&\mathcal{C}_{2r}^{+},\\
            &h\equiv0&\mbox{in }&\mathcal{C}_{2r}^{-}.
        \end{aligned}\right.
    \end{equation*}
    Then, one has
    \begin{equation*}
        h(r\vec{e}_{n})\sim r^{-\frac{n}{2}}\|h\|_{L^{2}(\mathcal{C}_{r}^{+})}\sim\|h\|_{L^{\infty}(\mathcal{C}_{r}^{+})}.
    \end{equation*}
    Here (and later throughout this paper), the notation ``$\sim$'' means that the terms are compatible, with ratios bounded from above and below by constants depending only on $(n,L)$.
\end{lemma}
\begin{proof}
    The fact that $r^{-n}\|h\|_{L^{1}(\mathcal{C}_{r}^{+})}\lesssim\|h\|_{L^{\infty}(\mathcal{C}_{r}^{+})}$ is obvious. The fact that $h(r\vec{e}_{n})\lesssim r^{-n}\|h\|_{L^{1}(\mathcal{C}_{r}^{+})}$ follows from applying the interior Harnack principle to $h$ in $B_{\frac{r}{2\sqrt{L^{2}+1}}}(\frac{r}{2}\vec{e}_{n})$. Finally, the fact that $\|h\|_{L^{\infty}(\mathcal{C}_{r}^{+})}\lesssim h(r\vec{e}_{n})$ was already shown in \cite[Proof of Theorem 1.1, Step 2]{DS20}, and the idea is similar to \eqref{eq. idea of DS20}.
\end{proof}
As a result, we have the following $L^{2}$ growth rate estimate, given that \eqref{eq. growth rate of H is 1.9} holds.
\begin{corollary}\label{cor. L2 version of subqudratic growth}
    Let $L=[g]_{C^{0,1}(B_{2R}')}<\infty$. Assume that the function $H(x)$ satisfying \eqref{eq. fixed harmonic H} satisfies \eqref{eq. growth rate of H is 1.9} for some $K>0$ and $\beta<2$. Then, one has
    \begin{equation*}
        \frac{\|H\|_{L^{2}(\mathcal{C}_{t_{2}}^{+})}^{2}}{\|H\|_{L^{2}(\mathcal{C}_{t_{1}}^{+})}^{2}}\leq C(n,L,K,\beta)\cdot\frac{t_{2}^{n+2\beta}}{t_{1}^{n+2\beta}},\quad\mbox{for all }0<t_{1}<t_{2}\leq R.
    \end{equation*}
\end{corollary}

In the end of this section, we will show that the harmonic function $H$ grows sub-quadratically near the boundary (see Lemma~\ref{lem. small slope implies growth rate <2} below) when $\displaystyle L=[g]_{C^{0,1}(B_{2R}')}<\frac{1}{\sqrt{n-1}}$. This lemma will be used to prove Theorem~\ref{thm. main result} in Section \ref{sec. Proof of main results}.
\begin{lemma}\label{lem. small slope implies growth rate <2}
Let $n\ge2$, and suppose that the boundary graph satisfies
\begin{equation*}
    L=[g]_{C^{0,1}(B_{2R}')}<\frac{1}{\sqrt{n-1}},\quad g(0)=0.
\end{equation*}
Let $H>0$ satisfy \eqref{eq. fixed harmonic H}. Then there are $c(n,L)>0$ and $\beta(n,L)<2$, such that
\begin{equation*}
    \frac{H(l_{1}\vec{e}_{n})}{H(l_{2}\vec{e}_{n})}\geq c\left(\frac{l_{1}}{l_{2}}\right)^\beta,\quad\mbox{for all }0<l_{1}<l_{2}\leq R.
\end{equation*}
\end{lemma}

\begin{proof}
Fix a constant $M$ with $L<M<\displaystyle\frac{1}{\sqrt{n-1}}$ (for example, $\displaystyle M=\frac{L}{2}+\frac{1}{2\sqrt{n-1}}$) and set $\text{Cone}_{M}=\{x_{n}>M|x'|\}$. Clearly, $\text{Cone}_{M}\cap B_{r}\subseteq\mathcal{C}_{2R}^{+}$ for $r$ sufficiently small. Write $\Sigma_{M}=\text{Cone}_{M}\cap\partial B_{1}$ and let $\lambda_{1}(\Sigma_{M})$ be the first Dirichlet eigenvalue of $-\Delta_{\partial B_{1}}$ on $\Sigma_{M}$. Then, there is a homogeneous harmonic function $\Phi_{M}:\text{Cone}_{M}\to\mathbb{R}_{+}$ vanishing on $\partial(\text{Cone}_{M})$ that takes the form
\begin{equation*}
    \Phi_{M}(x)=|x|^{\beta}\varphi_{M}(\frac{x}{|x|}),\quad\mbox{where }\beta>0\mbox{ and }\beta(\beta+n-2)=\lambda_{1}(\Sigma_{M}).
\end{equation*}
Here, we assume that $\Phi_{M}$ is normalized such that $\Phi_{M}(\vec{e}_{n})=1$.

We claim that $\beta<2$. Indeed, we notice that the polynomial $(n-1)x_{n}^{2}-|x'|^{2}$ is quadratic, harmonic and positive in $\text{Cone}_{\frac{1}{\sqrt{n-1}}}$. Since $\Sigma_{\frac{1}{\sqrt{n-1}}}\subset\subset\Sigma_{M}$, we get that
\begin{equation*}
    \lambda_{1}(\Sigma_{M})<\lambda_{1}(\Sigma_{\frac{1}{\sqrt{n-1}}}),
\end{equation*}
and thus $\beta<2$.

Let $H$ satisfy \eqref{eq. fixed harmonic H}. For simplicity, assume that $H(l_{2}\vec{e}_{n})=1$. Since $M>L=[g]_{C^{0,1}(B_{2R}')}$, applying the interior Harnack principle yields that
\begin{equation*}
    H(x)\sim1,\quad\mbox{for all }x\in\text{Cone}_{M}\cap\partial B_{l_{2}}.
\end{equation*}
Therefore, there exists a constant $c_{1}=c_{1}(n,L)\sim1$, such that
\begin{equation*}
    H\geq c_{1}\cdot(l_{2})^{-\beta}\cdot\Phi_{M}\quad\mbox{on }\partial(B_{l_{2}}\cap\text{Cone}_{M}).
\end{equation*}
Using the maximum principle and the $\beta$-homogeneity of $\Phi_{M}$ gives that
\begin{equation*}
    H(l_{1}\vec{e}_{n})\geq c_{1}\cdot(l_{2})^{-\beta}\cdot\Phi_{M}(l_{1}\vec{e}_{n})=c_{1}\cdot\big(\frac{l_{1}}{l_{2}}\big)^{\beta}.
\end{equation*}
This finishes the proof of Lemma~\ref{lem. small slope implies growth rate <2}.
\end{proof}

\section{Harnack principles for mixed order harmonic functions}\label{sec. Harnack principles for mixed order harmonic functions}
Now we introduce several Harnack principles for mixed order harmonic functions. The first one is the estimate of the tail term.
\begin{lemma}\label{lem. tail estimate}
    Assume that $u\geq0$ in $\mathbb{R}^{n}$ and satisfies $(-\Delta)^{s}u-\Delta u=0$ in $B_{r}$ for some $r\leq1$. Then, there is a constant $C=C(n,s)$ such that
    \begin{equation*}
        \int_{x\in B_{r}}\frac{|u(x)|}{r^{n+2s}}dx+\int_{x\notin B_{r}}\frac{|u(x)|}{|x|^{n+2s}}dx\leq\frac{C}{r^{2}}u(0).
    \end{equation*}
\end{lemma}
\begin{proof}
    Our proof is inspired by \cite[Proposition 2.3.4]{BV15}. Without loss of generality, we assume that $u(0)=1$. Let $\Gamma(x)\geq0$ be a smooth function satisfying $supp(\Gamma)\subseteq B_{1/2}$ and $\Gamma(0)=1$. For $0<r\leq1$ and $h\geq0$, set
    \begin{equation*}
        \eta_{r,h}(x)=h\cdot\Gamma(\frac{x}{r})-1.
    \end{equation*}
    Clearly, by scaling we have
    \begin{equation*}
        \Big\|\Delta\eta_{r,h}\Big\|_{L^{\infty}(B_{r/2})}\leq\frac{C\cdot h}{r^{2}}\mbox{ and }\Big\|(-\Delta)^{s}\eta_{r,h}\Big\|_{L^{\infty}(B_{r/2})}\leq\frac{C\cdot h}{r^{2s}}.
    \end{equation*}
    Since $r\leq1$, it follows that
    \begin{equation*}
        \Big|(-\Delta)^{s}\eta_{r,h}-\Delta\eta_{r,h}\Big|\leq\frac{C\cdot h}{r^{2}}\quad\mbox{in }B_{r/2}.
    \end{equation*}
    Since $\eta_{r,h}(x)<0\leq u(x)$ for all $x\notin B_{r/2}$, and since $\eta_{r,0}(x)<0\leq u(x)$ for all $x\in\mathbb{R}^{n}$, we can increase $h$ from $0$ till the graph of $\eta_{r,h}$ touches the graph of $u$ for the first time.
    
    Let $h^{*}$ be the corresponding parameter and let $x^{*}$ be the touch point. Then,
    \begin{equation}\label{eq. second derivative test}
        \eta_{r,h^{*}}(x)\leq u(x)\mbox{ in }\mathbb{R}^{n},\quad\mbox{and }\eta_{r,h^{*}}(x^{*})=u(x^{*}).
    \end{equation}
    Setting $x=0$ in \eqref{eq. second derivative test} and recalling the assumption $u(0)=1$ imply that $h^{*}\leq2$. Besides, since $\eta_{r,h^{*}}(x)<0$ in $B_{r/2}^{c}$, we must have $x^{*}\in B_{r/2}$, which further implies that
    \begin{equation*}
        \Big|(-\Delta)^{s}\eta_{r,h^{*}}(x^{*})-\Delta\eta_{r,h^{*}}(x^{*})\Big|\leq\frac{C}{r^{2}}.
    \end{equation*}
    Since $(-\Delta)^{s}u-\Delta u=0$ at $x^{*}\in B_{r/2}$, this implies 
    \begin{equation*}
        \Big((-\Delta)^{s}-\Delta\Big)(\eta_{r,h^{*}}-u)(x^{*})\leq\frac{C}{r^{2}}.
    \end{equation*}
    By \eqref{eq. second derivative test}, we must have $\Delta(\eta_{r,h^{*}}-u)(x^{*})\leq0$, and thus
    \begin{equation*}
        \frac{C}{r^{2}}\geq(-\Delta)^{s}(\eta_{r,h^{*}}-u)(x^{*})\geq C_{n,s}\int_{y\notin B_{r}}\frac{(u-\eta_{r,h^{*}})(y)}{|x^{*}-y|^{n+2s}}dy+C_{n,s}\int_{B_{r}}\frac{(u-\eta_{r,h^{*}})(y)}{r^{n+2s}}dy.
    \end{equation*}
    By noticing $\eta_{r,h^{*}}(y)\leq0$ and $|x^{*}-y|\sim|y|$ in $B_{r}^{c}$, we have $\displaystyle\int_{y\notin B_{r}}\frac{u(y)}{|y|^{n+2s}}dy\leq\frac{C}{r^{2}}$. This completes the proof of Lemma~\ref{lem. tail estimate}.
\end{proof}

The second one is the interior Harnack principle.
\begin{lemma}\label{lem. GK22 8.3 mixed order interior Harnack}
    Assume that $u$ satisfies
    \begin{equation*}
        (-\Delta)^{s}u-\Delta u=0\mbox{ in }B_{r},\quad\mbox{and }u\geq0\mbox{ in }\mathbb{R}^{n},
    \end{equation*}
    where $r\leq1$ is arbitrary. Then
    \begin{equation*}
        \sup_{B_{r/2}}u\leq C(n,s)\cdot\inf_{B_{r/2}}u.
    \end{equation*}
\end{lemma}
\begin{proof}
    It suffices to apply \cite[Theorem 8.3]{GK22} with $p=2$ and $u_{-}\equiv0$.
\end{proof}

The third one is the De Giorgi estimate.
\begin{lemma}\label{lem. GK22 4.2 mixed order De Giorgi}
    Let $r\leq1$ and assume that $u$ satisfies $(-\Delta)^{s}u-\Delta u=f$ in $B_{r}$, then
    \begin{equation*}
        \|u\|_{L^{\infty}(B_{r/2})}\leq C(n,s)\cdot\Big\{r^{-\frac{n}{2}}\|u\|_{L^{2}(B_{r})}+r^{2}\int_{x\notin B_{r}}\frac{|u(x)|}{|x|^{n+2s}}dx+r^{2}\|f\|_{L^{\infty}(B_{r})}\Big\}.
    \end{equation*}
\end{lemma}
\begin{proof}
    It suffices to decompose $u=u_{1}+u_{2}$, where $u_{1}$ satisfies a homogeneous equation with nonzero exterior data, and $u_{2}$ satisfies a non-homogeneous equation with zero exterior data. We first apply the maximum principle (using the barrier function in \cite[Lemma 2.4]{WWZ26}) and obtain that $\|u_{2}\|_{L^{\infty}(B_{r})}\leq Cr^{2}\|f\|_{L^{\infty}(B_{r})}$. By the triangle inequality, we have an estimate of $\|u_{1}\|_{L^{2}(B_{r})}$. Applying \cite[Theorem 4.2]{GK22} to $u_{1}$ gives the $L^{\infty}(B_{r/2})$ estimate of $u_{1}$. Combining the $L^{\infty}$ estimates of $u_{1}$ and $u_{2}$ gives the desired estimate.
\end{proof}

The fourth one is interior H\"{o}lder regularity.
\begin{lemma}\label{lem. interiorholder}
 Let $r\leq1$ and assume that $u$ satisfies $(-\Delta)^{s}u-\Delta u=f$ in $B_{r}$ with $f\in L^{\infty}(B_{r})$, then for any $0<\alpha<1$,
 \begin{eqnarray*}
     [u]_{C^{\alpha}(B_{r/2})}\leq C(n,s)r^{-\alpha}\cdot\Big\{\|u\|_{L^{\infty}(B_{r})}+r^{2}\int_{x\notin B_{r}}\frac{|u(x)|}{|x|^{n+2s}}dx+r^{2}\|f\|_{L^{\infty}(B_{r})}\Big\}.
 \end{eqnarray*}
\end{lemma}
\begin{proof}
    This is a straight result by \cite[Theorem 1.1 and Corollary 1.2]{WWZ26}).
\end{proof}


The fifth one is the following lemma, which illustrates the equivalence for mixed order harmonic functions in upper cylinder.
\begin{lemma}\label{prop. equivalence in upper cylinder}
    Let $r\leq1$ be arbitrary. Assume that $u$ satisfies
    \begin{equation}\label{eq. upper cylinder problem with arbitrary r}
        \left\{\begin{aligned}
            &(-\Delta)^{s}u-\Delta u=0\mbox{ and }u>0\quad\mbox{in }\mathcal{C}_{2r}^{+},\\
            &u\equiv0\mbox{ in }\mathcal{C}_{2r}^{-},\quad u\geq0\mbox{ in }\mathbb{R}^{n},\quad u\in\mathcal{L}_{2s}(\mathbb{R}^{n}).
        \end{aligned}\right.
    \end{equation}
    Here, we require that $n\geq2$. Then, one has
    \begin{equation*}
        u(r\vec{e}_{n})\sim r^{-\frac{n}{2}}\|u\|_{L^{2}(\mathcal{C}_{r}^{+})}\sim\|u\|_{L^{\infty}(\mathcal{C}_{r}^{+})}.
    \end{equation*}
\end{lemma}

In order to prove Lemma~\ref{prop. equivalence in upper cylinder}, we first prove Lemma~\ref{lem. tail estimate in upper cylinder} and Lemma~\ref{lem. weak Harnack for L^epsilon, mixed order localized} below.
\begin{lemma}\label{lem. tail estimate in upper cylinder}
    Let $r\leq1$ and assume that $u$ satisfies \eqref{eq. upper cylinder problem with arbitrary r}. Then, for every $\epsilon>0$, one has
    \begin{equation*}
        r^{2}\int_{x\in\mathcal{C}_{r}}\frac{|u|}{r^{n+2s}}dx+r^{2}\int_{x\notin\mathcal{C}_{r}}\frac{|u|}{|x|^{n+2s}}dx\leq C(n,s,\epsilon)\cdot r^{-\frac{n}{\epsilon}}\Big(\int_{\mathcal{C}_{r}}u^{\epsilon}dx\Big)^{\frac{1}{\epsilon}}.
    \end{equation*}
\end{lemma}
\begin{proof}
    Let $\Omega:=B_{\frac{r}{8\sqrt{L^{2}+1}}}(\frac{r}{2}\vec{e}_{n})$ and $\Omega'=B_{\frac{r}{4\sqrt{L^{2}+1}}}(\frac{r}{2}\vec{e}_{n})$. Clearly, one has
    \begin{equation*}
        \Omega\subseteq\Omega'\subseteq\mathcal{C}_{r}^{+}\quad\mbox{and }|x-y|\sim|x-\frac{r}{2}\vec{e}_{n}|\mbox{ for }(x,y)\in(\Omega')^{c}\times\Omega.
    \end{equation*}
    Then, applying Lemma~\ref{lem. tail estimate} yields that
    \begin{equation*}
        r^{2}\int_{\Omega'}\frac{|u|}{r^{n+2s}}dx+r^{2}\int_{x\notin\Omega'}\frac{|u|}{|x-\frac{r}{2}\vec{e}_{n}|^{n+2s}}dx\lesssim\inf_{\Omega}u\lesssim r^{-\frac{n}{\epsilon}}\Big(\int_{\mathcal{C}_{r}}u^{\epsilon}dx\Big)^{\frac{1}{\epsilon}}.
    \end{equation*}
    Notice that $|x-\frac{r}{2}\vec{e}_{n}|\sim r$ for $x\in\mathcal{C}_{r}\setminus\Omega'$, and that $|x-\frac{r}{2}\vec{e}_{n}|\sim|x|$ for $x\notin\mathcal{C}_{r}$. Then, we have finished the proof of Lemma~\ref{lem. tail estimate in upper cylinder}.
\end{proof}

\begin{lemma}\label{lem. weak Harnack for L^epsilon, mixed order localized}
    Assume that the dimension is $n\geq2$. Let $r\leq1$ and assume that $u\in C(\mathcal{C}_{2r})$ satisfies \eqref{eq. upper cylinder problem with arbitrary r}. Then, for every $\epsilon>0$, one has
    \begin{equation*}
        \|u\|_{L^{\infty}(\mathcal{C}_{r})}\leq C(n,s,L,\epsilon)\cdot r^{-\frac{n}{\epsilon}}\Big(\int_{\mathcal{C}_{2r}}u^{\epsilon}dx\Big)^{\frac{1}{\epsilon}}.
    \end{equation*}
\end{lemma}
\begin{proof}
    Without loss of generality, we add the following normalization assumption:
    \begin{equation}\label{eq. normalization for weak harnack (subsolution for mixed)}
        r^{-\frac{n}{\epsilon}}\Big(\int_{\mathcal{C}_{2r}}u^{\epsilon}dx\Big)^{\frac{1}{\epsilon}}=1.
    \end{equation}
    Then, the goal is to show $\|u\|_{L^{\infty}(\mathcal{C}_{r}^{+})}\leq C_{0}(n,s,L,\epsilon)$. First, it follows from Lemma~\ref{lem. tail estimate in upper cylinder} that
    \begin{equation}\label{eq. tail normalized}
        r^{2}\int_{x\in\mathcal{C}_{r}}\frac{|u|}{r^{n+2s}}dx+r^{2}\int_{x\notin\mathcal{C}_{r}}\frac{|u|}{|x|^{n+2s}}dx\leq C.
    \end{equation}
    The boundedness of $\|u\|_{L^{\infty}(\mathcal{C}_{r})}$ is to be proved by contradiction. Suppose that $u(x_{0})\geq C_{0}(n,s,L,\epsilon)$ for some $x_{0}\in\mathcal{C}_{r}^{+}$ and $C_{0}(n,s,L,\epsilon)$ large (to be decided later). Our goal is to construct a sequence $\{x_{k}\}\subseteq\mathcal{C}_{\frac{3}{2}r}$ satisfying
    \begin{equation*}
        u(x_{k+1})\geq2\cdot u(x_{k}),\quad|x_{k+1}-x_{k}|\leq C(n,s,L,\epsilon)\cdot r\cdot u(x_{k})^{-\sigma(n,s,L,\epsilon)}.
    \end{equation*}
    In fact, for each $k\geq0$, we consider the truncated function
    \begin{equation*}
        v_{k}(x):=\max\big\{u(x)-\frac{1}{2}u(x_{k}),0\big\}.
    \end{equation*}
    Clearly, one has $(-\Delta)^{s}v_{k}-\Delta v_{k}\leq0$ in $\mathcal{C}_{2r}^{+}$. Moreover, the assumption \eqref{eq. normalization for weak harnack (subsolution for mixed)} implies
    \begin{equation}\label{eq. supp(vk) measure}
        \Big|supp(v_{k})\cap\mathcal{C}_{2r}\Big|\leq2^{\epsilon}\cdot r^{n}\cdot u(x_{k})^{-\epsilon}.
    \end{equation}
    Let $r_{k}$ be the supremum of $\rho>0$ where $\rho$ radius such that
    \begin{equation*}
        r_{k}:=\sup\Big\{\rho>0:B_{\rho}(x_{k})\subseteq\mathcal{C}_{2r}\mbox{ and }u\leq2\cdot u(x_{k})\mbox{ in }B_{\rho}(x_{k})\Big\}.
    \end{equation*}
    Applying Lemma~\ref{lem. GK22 4.2 mixed order De Giorgi} yields that
    \begin{equation*}
        \frac{1}{2}u(x_{k})=v_{k}(x_{k})\leq C\cdot\Big(r_{k}^{-\frac{n}{2}}\|v_{k}\|_{L^{2}(B_{r_{k}}(x_{k}))}+r_{k}^{2}\int_{x\notin B_{r_{k}/2}(x_{k})}\frac{|v_{k}|}{|x-x_{k}|^{n+2s}}dx\Big).
    \end{equation*}
    Since $|v_{k}|\leq\frac{3}{2}u(x_{k})$ in $B_{r_{k}}(x_{k})$, it follows from \eqref{eq. supp(vk) measure} that
    \begin{equation*}
        r_{k}^{-\frac{n}{2}}\|v_{k}\|_{L^{2}(B_{r_{k}}(x_{k}))}\leq C\big(\frac{r}{r_{k}}\big)^{\frac{n}{2}}u(x_{k})^{1-\frac{\epsilon}{2}}.
    \end{equation*}
    Since $|v_{k}|\leq u$, and since
    \begin{equation*}
        \frac{1}{|x-x_{k}|^{n+2s}}\leq C(\frac{r}{r_{k}})^{n+2s}\frac{1}{|x|^{n+2s}}\mbox{ for }x\notin B_{r_{k}/2}(x_{k}),
    \end{equation*}
    it follows from \eqref{eq. tail normalized} that
    \begin{equation*}
        \int_{x\notin B_{r_{k}/2}(x_{k})}\frac{|v_{k}|}{|x-x_{k}|^{n+2s}}dx\leq C(\frac{r}{r_{k}})^{n+2s}\int_{x\notin\mathcal{C}_{r}}\frac{|u|dx}{|x|^{n+2s}}+C\int_{\mathcal{C}_{r}}\frac{|u|dx}{r_{k}^{n+2s}}\leq\frac{C}{r_{k}^{n+2s}}\cdot r^{n+2s-2}.
    \end{equation*}
    Therefore, it follows that
    \begin{equation*}
        u(x_{k})\leq C\cdot\big(\frac{r}{r_{k}}\big)^{\frac{n}{2}}u(x_{k})^{1-\frac{\epsilon}{2}}+C\cdot\big(\frac{r}{r_{k}}\big)^{n+2s-2}.
    \end{equation*}
    If $\lambda=r_{k}/r$, then $\lambda$ satisfies
    \begin{equation*}
        1\leq C\cdot\lambda^{-\frac{n}{2}}\cdot u(x_{k})^{-\frac{\epsilon}{2}}+C\cdot\lambda^{2-n-2s} u(x_{k})^{-1}
    \end{equation*}
    Since $n\geq2$ and since $u(x_{k})\geq u(x_{0})\gg1$, the equation above implies that
    \begin{equation*}
        \lambda\leq C\cdot u(x_{k})^{-\sigma},\quad\mbox{where }\sigma=\sigma(n,s,L,\epsilon)>0\mbox{ and }C=C(n,s,L,\epsilon)>0.
    \end{equation*}
    
    If $u(x_{0})\geq C_{0}(n,s,L,\epsilon)$ is sufficiently large, then for all $k\geq0$, one always has
    \begin{equation*}
        u(x_{k})\geq2^{k}u(x_{0}),\quad\sum_{k=0}^{\infty}r_{k}\leq\frac{r}{100\sqrt{L^{2}+1}},\quad|x_{k+1}-x_{k}|\leq r_{k},\quad x_{k}\in\mathcal{C}_{\frac{3}{2}}.
    \end{equation*}
    In fact, since $\sum_{k=0}^{\infty}r_{k}\leq\frac{r}{100\sqrt{L^{2}+1}}$, one always has $B_{r_{k}}(x_{k})\subseteq\mathcal{C}_{\frac{3}{2}r}$, so $\|u\|_{L^{\infty}(B_{r_{k}}(x_{k}))}\geq2u(x_{k})$. Therefore, there exists a point $x_{k+1}\in B_{r_{k}}(x_{k})$ with $u(x_{k+1})\geq2u(x_{k})$.
    
    Let $x_{\infty}=\displaystyle\lim_{k\to\infty}x_{k}$, then $x_{\infty}\in\overline{\mathcal{C}_{\frac{3}{2}r}}$ is well-defined. However, as we assume that $u\in C(\mathcal{C}_{2r})$, we have
    \begin{equation*}
        u(x_{\infty})\geq\liminf_{k\to\infty}u(x_{k})=+\infty,
    \end{equation*}
    which is a contradiction. Hence, the proof of Lemma~\ref{lem. weak Harnack for L^epsilon, mixed order localized} is completed.
\end{proof}

Now, let us give the proof of Lemma~\ref{prop. equivalence in upper cylinder}.
\begin{proof}[Proof of Lemma~\ref{prop. equivalence in upper cylinder}]
    Obviously, we have $r^{-\frac{n}{2}}\|u\|_{L^{2}(\mathcal{C}_{r}^{+})}\lesssim\|u\|_{L^{\infty}(\mathcal{C}_{r}^{+})}$. Besides, it follows from Lemma~\ref{lem. GK22 8.3 mixed order interior Harnack} that $u(x)\sim u(r\vec{e}_{n})$ for $x\in B_{\frac{r}{2\sqrt{L^{2}+1}}}(r\vec{e}_{n})$, hence implying $u(r\vec{e}_{n})\lesssim r^{-\frac{n}{2}}\|u\|_{L^{2}(\mathcal{C}_{r}^{+})}$. Therefore, it remains to show that $\|u\|_{L^{\infty}(\mathcal{C}_{r}^{+})}\lesssim u(r\vec{e}_{n})$.

    To see this, we first follow the argument in \cite[Proof of Theorem 1.1, Step 2]{DS20}. By repeatedly applying Lemma~\ref{lem. GK22 8.3 mixed order interior Harnack}, we obtain that
    \begin{equation*}
        u(x)\lesssim u(r\vec{e}_{n})\cdot\Big(\frac{|x_{n}-g(x')|}{r}\Big)^{-p}\quad\mbox{in }\mathcal{C}_{\frac{3}{2}r}^{+}
    \end{equation*}
    for some $p=p(n,s,L)>0$, which further implies that
    \begin{equation*}
        r^{-\frac{n}{\epsilon}}\Big(\int_{\mathcal{C}_{\frac{3}{2}r}^{+}}u(x)^{\epsilon}dx\Big)^{\frac{1}{\epsilon}}\lesssim u(r\vec{e}_{n})\quad\mbox{for some }\epsilon=\epsilon(n,s,L)>0.
    \end{equation*}
    Applying Lemma~\ref{lem. weak Harnack for L^epsilon, mixed order localized} yields that $\|u\|_{L^{\infty}(\mathcal{C}_{r}^{+})}\lesssim u(r\vec{e}_{n})$. This completes the proof of Lemma~\ref{prop. equivalence in upper cylinder}.
\end{proof}

\section{Energy estimates in Sobolev spaces}\label{sec. Energy estimates in Sobolev spaces}
\subsection{Integration by parts}
\begin{lemma}\label{lem. how to puncture}
    Let $\Omega\in\mathbb{R}^{n}$ be a bounded open region. Let $v\in C^{1,1}_{\emph{loc}}(\Omega)\cap\mathcal{L}_{2s}(\mathbb{R}^{n})$ and let $\varphi\in C^{0,1}(\mathbb{R}^{n})$ with $supp(\varphi)\subset\subset\Omega$. Then, the following identity holds:
    \begin{equation*}
        \int_{\mathbb{R}^{n}}\varphi(x)\cdot(-\Delta)^{s}v(x)dx=C_{n,s}\int_{(x,y)\in\mathbb{R}^{n}\times\mathbb{R}^{n}}\frac{[\varphi(x)-\varphi(y)]\cdot[v(x)-v(y)]}{2|x-y|^{n+2s}}dxdy.
    \end{equation*}
\end{lemma}
\begin{proof}
    Consider the following punctured operator $L_{\delta}$:
    \begin{equation*}
        L_{\delta}v(x):=C_{n,s}\int_{\mathbb{R}^{n}\setminus B_{\delta}(x)}\frac{v(x)-v(y)}{|x-y|^{n+2s}}dy.
    \end{equation*}
    Since $v\in C^{1,1}_{\text{loc}}(\Omega)\cap\mathcal{L}_{2s}(\mathbb{R}^{n})$, we have the following convergence:
    \begin{equation*}
        \lim_{\delta\to0}\|L_{\delta}v(x)-(-\Delta)^{s}v(x)\|_{L^{\infty}(S)}=0,\quad\mbox{for all fixed }S\subset\subset\Omega.
    \end{equation*}
    As $supp(\varphi)\subset\subset\Omega$, this implies that
    \begin{equation*}
        \int_{\mathbb{R}^{n}}\varphi(x)\cdot(-\Delta)^{s}v(x)dx=\lim_{\delta\to0}\int_{\mathbb{R}^{n}}\varphi(x)\cdot L_{\delta}v(x)dx
    \end{equation*}
    Let us consider the following punctured region:
    \begin{equation*}
        \mathcal{P}_{\delta}=\{(x,y)\in\mathbb{R}^{n}\times\mathbb{R}^{n}:\ |x-y|\geq\delta\}.
    \end{equation*}
    Then, by the symmetry in $x$ and $y$, we have
    \begin{align*}
        &\int_{\mathbb{R}^{n}}\varphi(x)\cdot L_{\delta}v(x)dx=C_{n,s}\int_{(x,y)\in\mathcal{P}_{\delta}}\frac{\varphi(x)v(x)-\varphi(x)v(y)}{|x-y|^{n+2s}}dxdy\\
        =&C_{n,s}\int_{(x,y)\in\mathcal{P}_{\delta}}\frac{\varphi(x)v(x)+\varphi(y)v(y)-\varphi(x)v(y)-\varphi(y)v(x)}{2|x-y|^{n+2s}}dxdy\\
        =&C_{n,s}\int_{(x,y)\in\mathcal{P}_{\delta}}\frac{[\varphi(x)-\varphi(y)]\cdot[v(x)-v(y)]}{2|x-y|^{n+2s}}dxdy\\
        =&C_{n,s}\int_{(x,y)\in\mathcal{P}_{\delta}\setminus(supp(\varphi)^{c}\times supp(\varphi)^{c})}\frac{[\varphi(x)-\varphi(y)]\cdot[v(x)-v(y)]}{2|x-y|^{n+2s}}dxdy.
    \end{align*}
    On the other hand, we have
    \begin{align*}
        &C_{n,s}\int_{(x,y)\in\mathbb{R}^{n}\times\mathbb{R}^{n}}\frac{[\varphi(x)-\varphi(y)]\cdot[v(x)-v(y)]}{2|x-y|^{n+2s}}dxdy\\
        =&C_{n,s}\int_{(x,y)\notin(supp(\varphi)^{c}\times supp(\varphi)^{c})}\frac{[\varphi(x)-\varphi(y)]\cdot[v(x)-v(y)]}{2|x-y|^{n+2s}}dxdy.
    \end{align*}
    Therefore, we have
    \begin{align*}
        &\Big|\int_{\mathbb{R}^{n}}\varphi(x)\cdot L_{\delta}v(x)dx-C_{n,s}\int_{(x,y)\in\mathbb{R}^{n}\times\mathbb{R}^{n}}\frac{[\varphi(x)-\varphi(y)]\cdot[v(x)-v(y)]}{2|x-y|^{n+2s}}dxdy\Big|\\
        =&C_{n,s}\Big|\int_{(x,y)\in(\mathcal{P}_{\delta})^{c}\setminus(supp(\varphi)^{c}\times supp(\varphi)^{c})}\frac{[\varphi(x)-\varphi(y)]\cdot[v(x)-v(y)]}{2|x-y|^{n+2s}}dxdy\Big|.
    \end{align*}
    As $\varphi,v\in C^{0,1}_{\text{loc}}(\Omega)$, the value above tends to $0$ as $\delta\to0$, meaning that
    \begin{equation*}
        \lim_{\delta\to0}\int_{\mathbb{R}^{n}}\varphi(x)\cdot L_{\delta}v(x)dx=C_{n,s}\int_{(x,y)\in\mathbb{R}^{n}\times\mathbb{R}^{n}}\frac{[\varphi(x)-\varphi(y)]\cdot[v(x)-v(y)]}{2|x-y|^{n+2s}}dxdy.
    \end{equation*}
    Then, we have finished the proof of Lemma~\ref{lem. how to puncture}.
\end{proof}
\subsection{Caccioppoli estimates}
\begin{lemma}\label{lem. caccioppoli, a priori}
    Assume that $v,f\in C(\mathcal{C}_{2r})\cap C^{1,1}_{\emph{loc}}(\mathcal{C}_{2r}^{+})\cap\mathcal{L}_{2s}(\mathbb{R}^{n})$ where $r\leq1$. Assume that
    \begin{equation*}
        \left\{\begin{aligned}
            &(-\Delta)^{s}v-\Delta v\leq(-\Delta)^{s}f&\mbox{in }\mathcal{C}_{2r}^{+},\\
            &v=0&\mbox{in }\mathcal{C}_{2r}^{-}.
        \end{aligned}\right.
    \end{equation*}
    Let $v_{+}=\max\{v,0\}$. Then, there exists some $C=C(n,s,L)$, such that
    \begin{equation*}
        \|\nabla v_{+}\|_{L^{2}(\mathcal{C}_{r}^{+})}\leq C\cdot\Big\{r^{-1}\|v_{+}\|_{L^{2}(\mathcal{C}_{2r}^{+})}+r^{\frac{n}{2}+1}\int_{x\notin\mathcal{C}_{2r}}\frac{|v_{+}(x)|}{|x|^{n+2s}}dx+r^{1-s}[f]_{H^{s}(\mathcal{C}_{2r}^{+})}\Big\}.
    \end{equation*}
\end{lemma}
\begin{proof}
    Let $\eta\geq0$ be a smooth cut-off function satisfying
    \begin{equation*}
        \eta\equiv1\mbox{ in }\mathcal{C}_{r},\quad\eta\equiv0\mbox{ in }\mathbb{R}^{n}\setminus\mathcal{C}_{\frac{3}{2}r},\quad\|\nabla\eta\|_{L^{\infty}(\mathbb{R}^{n})}\leq\frac{C}{r}.
    \end{equation*}
    Let us consider the following non-negative truncation function:
    \begin{equation*}
        v_{\epsilon}(x)=\left\{\begin{aligned}
            &v(x)-\epsilon,&\mbox{if }&v(x)\geq\epsilon,\\
            &0,&\mbox{if }&v(x)\leq\epsilon.
        \end{aligned}\right.
    \end{equation*}
    By the assumption that $v(x)\in C(\mathcal{C}_{2r})\cap C^{1,1}_{\text{loc}}(\mathcal{C}_{2r}^{+})$ and that $v\equiv0$ in $\mathcal{C}_{2r}^{-}$, we get that
    \begin{equation*}
        \eta^{2}v_{\epsilon}\in C^{0,1}(\mathbb{R}^{n})\quad\mbox{and }supp(\eta^{2}v_{\epsilon})\subset\subset\mathcal{C}_{2r}^{+}.
    \end{equation*}
    Let us multiply both sides of $(-\Delta)^{s}v-\Delta v\leq(-\Delta)^{s}f$ by $\eta^{2}v_{\epsilon}$ and integrate in $\mathcal{C}_{2r}^{+}$, then
    \begin{align*}
        &\int_{\mathcal{C}_{2r}^{+}}\langle\nabla v,\nabla(\eta^{2}v_{\epsilon})\rangle dx+C_{n,s}\int_{\mathbb{R}^{n}\times\mathbb{R}^{n}}\frac{[\eta(x)^{2}v_{\epsilon}(x)-\eta(y)^{2}v_{\epsilon}(y)]\cdot[v(x)-v(y)]}{2|x-y|^{n+2s}}dxdy\\
        \leq&C_{n,s}\int_{\mathbb{R}^{n}\times\mathbb{R}^{n}}\frac{[\eta(x)^{2}v_{\epsilon}(x)-\eta(y)^{2}v_{\epsilon}(y)]\cdot[f(x)-f(y)]}{2|x-y|^{n+2s}}dxdy,
    \end{align*}
    where we have applied Lemma~\ref{lem. how to puncture} with $\varphi=\eta^{2}v_{\epsilon}$ and $v$ being sometimes replaced with $f$. In abbreviation, we write the identity above as
    \begin{equation*}
        \int_{\mathcal{C}_{2r}^{+}}\langle\nabla v,\nabla(\eta^{2}v_{\epsilon})\rangle dx+I_{1}\leq I_{2}.
    \end{equation*}
    
    As $\langle\nabla v,\nabla(\eta^{2}v_{\epsilon})\rangle=\langle\nabla v_{\epsilon},\nabla(\eta^{2}v_{\epsilon})\rangle$, we must have
    \begin{align*}
        \int_{\mathcal{C}_{2r}^{+}}\langle\nabla v,\nabla(\eta^{2}v_{\epsilon})\rangle dx=&\int_{\mathcal{C}_{2r}^{+}}|\nabla(\eta v_{\epsilon})|^{2}dx-\int_{\mathcal{C}_{2r}^{+}}v_{\epsilon}^{2}|\nabla\eta|^{2}dx\geq\big[\eta v_{\epsilon}\big]_{H^{1}(\mathcal{C}_{2r}^{+})}^{2}-\frac{C}{r^{2}}\big\|v_{\epsilon}\big\|_{L^{2}(\mathcal{C}_{2r}^{+})}^{2}.
    \end{align*}

    By listing all four cases where $v_{\epsilon}(x)$ or $v_{\epsilon}(y)$ is positive or zero, we see that the numerator of $I_{1}$ has the following lower bound:
    \begin{align*}
        &\big[\eta(x)^{2}v_{\epsilon}(x)-\eta(y)^{2}v_{\epsilon}(y)\big]\cdot\big[v(x)-v(y)\big]\geq\big[\eta(x)^{2}v_{\epsilon}(x)-\eta(y)^{2}v_{\epsilon}(y)\big]\cdot\big[v_{\epsilon}(x)-v_{\epsilon}(y)\big]\\
        =&\big|\eta(x)v_{\epsilon}(x)-\eta(y)v_{\epsilon}(y)\big|^{2}-v_{\epsilon}(x)v_{\epsilon}(y)\cdot\big[\eta(x)-\eta(y)\big]^{2}\\
        \geq&\big|\eta(x)v_{\epsilon}(x)-\eta(y)v_{\epsilon}(y)\big|^{2}-C\cdot\min\{\frac{|x-y|^{2}}{r^{2}},1\}\cdot v_{\epsilon}(x)v_{\epsilon}(y)\cdot\chi_{\mathcal{C}_{2r}}(x)\chi_{\mathcal{C}_{2r}}(y)\\
        &-C\cdot v_{\epsilon}(x)v_{\epsilon}(y)\cdot\chi_{\mathcal{C}_{3r/2}}(x)\big(1-\chi_{\mathcal{C}_{2r}}(y)\big)-C\cdot v_{\epsilon}(x)v_{\epsilon}(y)\cdot\chi_{\mathcal{C}_{3r/2}}(y)\big(1-\chi_{\mathcal{C}_{2r}}(x)\big),
    \end{align*}
    where we have used the fact $|\eta(x)-\eta(y)|\leq C\cdot\min\{\frac{|x-y|}{r},1\}$. Therefore, we have the following lower bound for $I_{1}$:
    \begin{equation*}
        I_{1}\geq\frac{1}{2}\big[\eta v_{\epsilon}\big]_{H^{s}(\mathbb{R}^{n})}^{2}-\frac{C}{r^{2s}}\big\|v_{\epsilon}\big\|_{L^{2}(\mathcal{C}_{2r})}^{2}-C\int_{x\in\mathcal{C}_{3r/2}}\int_{y\notin\mathcal{C}_{2r}}\frac{v_{\epsilon}(x)v_{\epsilon}(y)}{|x-y|^{n+2s}}dxdy.
    \end{equation*}
    For $(x,y)\in\mathcal{C}_{3r/2}\times(\mathcal{C}_{2r})^{c}$, one has $|x-y|\sim|y|$. Therefore,
    \begin{align*}
        \int_{x\in\mathcal{C}_{3r/2}}\int_{y\notin\mathcal{C}_{2r}}\frac{v_{\epsilon}(x)v_{\epsilon}(y)}{|x-y|^{n+2s}}dxdy\leq&C\int_{\mathcal{C}_{3r/2}}|v_{\epsilon}(x)|dx\cdot\int_{y\notin\mathcal{C}_{2r}}\frac{|v_{\epsilon}(y)|}{|y|^{n+2s}}dy\\
        \leq&\frac{C}{r^{2}}\|v_{\epsilon}\|_{L^{2}(\mathcal{C}_{2r})}^{2}+Cr^{n+2}\Big(\int_{y\notin\mathcal{C}_{2r}}\frac{|v_{\epsilon}(y)|}{|y|^{n+2s}}dy\Big)^{2}.
    \end{align*}
    In conclusion, we have
    \begin{equation*}
        I_{1}\geq\frac{1}{2}\big[\eta v_{\epsilon}\big]_{H^{s}(\mathbb{R}^{n})}^{2}-\frac{C}{r^{2}}\big\|v_{\epsilon}\big\|_{L^{2}(\mathcal{C}_{2r})}^{2}-Cr^{n+2}\Big(\int_{x\notin\mathcal{C}_{2r}}\frac{|v_{\epsilon}(x)|}{|x|^{n+2s}}dx\Big)^{2}.
    \end{equation*}
    
    By noticing
    \begin{align*}
        &\Big|\eta(x)^{2}v_{\epsilon}(x)-\eta(y)^{2}v_{\epsilon}(y)\Big|\\
        \leq&\Big|\eta(x)v_{\epsilon}(x)-\eta(y)v_{\epsilon}(y)\Big|\cdot\eta(x)+\Big|\eta(x)-\eta(y)\Big|\cdot\eta(y)v_{\epsilon}(y)\\
        \leq&\Big|\eta(x)v_{\epsilon}(x)-\eta(y)v_{\epsilon}(y)\Big|\cdot\chi_{\mathcal{C}_{2r}^{+}}(x)+C\cdot\min\{\frac{|x-y|}{r},1\}\cdot v_{\epsilon}(y)\cdot\chi_{\mathcal{C}_{2r}^{+}}(y),
    \end{align*}
    it then follows from the AM-GM inequality that
    \begin{eqnarray*}
        I_{2}&\leq&\frac{r^{2s-2}}{C}\big[\eta v_{\epsilon}\big]_{H^{s}(\mathbb{R}^{n})}^{2}+C r^{2-2s}\big[f\big]_{H^{s}(\mathcal{C}_{2r}^{+})}^{2}+\frac{C}{r^{2s}}\cdot r^{2s-2}\big\|v_{\epsilon}\big\|_{L^{2}(\mathcal{C}_{2r})}^{2}\\
        &\leq&\frac{1}{C}\big[\eta v_{\epsilon}\big]_{H^{1}(\mathcal{C}_{2r}^{+})}^{2}+C r^{2-2s}\big[f\big]_{H^{s}(\mathcal{C}_{2r}^{+})}^{2}+\frac{C}{r^{2}}\big\|v_{\epsilon}\big\|_{L^{2}(\mathcal{C}_{2r})}^{2}.
    \end{eqnarray*}

    Summarizing all estimates obtained above gives that
    \begin{equation*}
        [\eta v_{\epsilon}]_{H^{1}(\mathcal{C}_{2r}^{+})}^{2}\leq C\cdot\Big\{r^{-2}\|v_{\epsilon}\|_{L^{2}(\mathcal{C}_{2r})}^{2}+r^{n+2}\Big(\int_{x\notin\mathcal{C}_{2r}}\frac{|v_{\epsilon}(x)|}{|x|^{n+2s}}dx\Big)^{2}+r^{2-2s}[f]_{H^{s}(\mathcal{C}_{2r}^{+})}^{2}\Big\}.
    \end{equation*}
    Here, the term $[\eta v_{\epsilon}]_{H^{s}(\mathbb{R}^{n})}^{2}$ on the left hand side is just omitted, as it can be totally absorbed by $[\eta v_{\epsilon}]_{H^{1}(\mathbb{R}^{n})}^{2}$ (notice that $\eta v_{\epsilon}$ is supported in $B_{5\sqrt{L^{2}+1}}$). By sending $\epsilon\to0$, the proof of Lemma~\ref{lem. caccioppoli, a priori} is finished.
\end{proof}

\begin{lemma}\label{lem. caccioppoli, 0 exterior condition}
    Assume that $v,f\in C(\mathcal{C}_{2r})\cap C^{1,1}_{\emph{loc}}(\mathcal{C}_{2r}^{+})\cap\mathcal{L}_{2s}(\mathbb{R}^{n})$ where $r\leq1$. Assume that
    \begin{equation*}
        \left\{\begin{aligned}
            &(-\Delta)^{s}v-\Delta v=(-\Delta)^{s}f&\mbox{in }&\mathcal{C}_{2r}^{+},\\
            &v=0&\mbox{in }&C_{4r}\setminus\mathcal{C}_{2r}^{+},\\
            &v\in \mathcal{L}_{2s}(\mathbb{R}^{n}\setminus C_{4r}).
        \end{aligned}\right.
    \end{equation*}
    Let $v_{\pm}=\max\{\pm v,0\}$. Then, there exists some $C=C(n,s,L)$, such that
    \begin{equation*}
        \|\nabla v_{\pm }\|_{L^{2}(\mathcal{C}_{2r}^{+})}\leq C\cdot\Big\{r^{1-s}[f]_{H^{s}(\mathcal{C}_{2r}^{+})}+r^{\frac{n}{2}+1}\int_{x\notin\mathcal{C}_{4r}}\frac{|v_{\pm}(x)|}{|x|^{n+2s}}dx\Big\}.
    \end{equation*}
\end{lemma}
\begin{proof}
   We take smooth cut-off function $\eta\geq0$ satisfying
    \begin{equation*}
        \eta\equiv1\mbox{ in }\mathcal{C}_{3r},\quad\eta\equiv0\mbox{ in }\mathbb{R}^{n}\setminus\mathcal{C}_{4r},\quad\|\nabla\eta\|_{L^{\infty}(\mathbb{R}^{n})}\leq\frac{C}{r},
    \end{equation*}
     Let us consider the following nonnegative truncation function:
    \begin{equation*}
        v_{\epsilon}(x)=\left\{\begin{aligned}
            &v(x)-\epsilon,&\mbox{if }&v(x)\geq\epsilon,\\
            &0,&\mbox{if }&v(x)\leq\epsilon.
        \end{aligned}\right.
    \end{equation*}
    By the assumption that $v(x)\in C(\mathcal{C}_{2r})\cap C^{1,1}_{\text{loc}}(\mathcal{C}_{2r}^{+})$ and that $v\equiv0$ in $\mathcal{C}_{2r}^{-}\cup(C_{4r}\setminus\mathcal{C}_{2r}^{+})$, it holds that
    \begin{equation*}
        \eta^{2}v_{\epsilon}\in C^{0,1}(\mathbb{R}^{n})\quad\mbox{and }\eta^{2}v_{\epsilon}=0~\text{in}~\mathbb{R}^{n}\setminus\mathcal{C}_{2r}^{+}.
    \end{equation*}
    Multiplying both sides of $(-\Delta)^{s}v-\Delta v=(-\Delta)^{s}f$ by $\eta^{2}v_{\epsilon}$ and integrating gives
    \begin{align*}
        &\int_{\mathcal{C}_{2r}^{+}}\langle\nabla v,\nabla(\eta^{2}v_{\epsilon})\rangle dx+C_{n,s}\int_{\mathbb{R}^{n}\times\mathbb{R}^{n}}\frac{[\eta(x)^{2}v_{\epsilon}(x)-\eta(y)^{2}v_{\epsilon}(y)]\cdot[v(x)-v(y)]}{2|x-y|^{n+2s}}dxdy\\
        =&C_{n,s}\int_{\mathbb{R}^{n}\times\mathbb{R}^{n}}\frac{[\eta(x)^{2}v_{\epsilon}(x)-\eta(y)^{2}v_{\epsilon}(y)]\cdot[f(x)-f(y)]}{2|x-y|^{n+2s}}dxdy,
    \end{align*}
    where we have applied Lemma~\ref{lem. how to puncture} with $\varphi=\eta^{2}v_{\epsilon}$ and $v$ being sometimes replaced with $f$. In abbreviation, we write the identity above as
    \begin{equation*}
        \int_{\mathcal{C}_{2r}^{+}}\langle\nabla v,\nabla(\eta^{2}v_{\epsilon})\rangle dx+I_{1}=I_{2}.
    \end{equation*}
    
    As $\langle\nabla v,\nabla(\eta^{2}v_{\epsilon})\rangle=\langle\nabla v_{\epsilon},\nabla(\eta^{2}v_{\epsilon})\rangle$, we must have
    \begin{align*}
        \int_{\mathcal{C}_{2r}^{+}}\langle\nabla v,\nabla(\eta^{2}v_{\epsilon})\rangle dx=&\int_{\mathcal{C}_{2r}^{+}}\langle\nabla v_{\epsilon},\nabla(\eta^{2}v_{\epsilon})\rangle dx=\big[v_{\epsilon}\big]_{H^{1}(\mathcal{C}_{2r}^{+})}^{2}.
    \end{align*}

    By listing all four cases where $v_{\epsilon}(x)$ or $v_{\epsilon}(y)$ is positive or zero, we see that the numerator of $I_{1}$ has the following lower bound:
    \begin{align*}
        &\big[\eta(x)^{2}v_{\epsilon}(x)-\eta(y)^{2}v_{\epsilon}(y)\big]\cdot\big[v(x)-v(y)\big]\geq\big[\eta(x)^{2}v_{\epsilon}(x)-\eta(y)^{2}v_{\epsilon}(y)\big]\cdot\big[v_{\epsilon}(x)-v_{\epsilon}(y)\big]\\
        =&\big|\eta(x)v_{\epsilon}(x)-\eta(y)v_{\epsilon}(y)\big|^{2}-v_{\epsilon}(x)v_{\epsilon}(y)\cdot\big[\eta(x)-\eta(y)\big]^{2}\\
        \geq&\big|\eta(x)v_{\epsilon}(x)-\eta(y)v_{\epsilon}(y)\big|^{2}
        -C\cdot v_{\epsilon}(x)v_{\epsilon}(y)\cdot\chi_{\mathcal{C}_{2r}}(x)\big(1-\chi_{\mathcal{C}_{4r}}(y)\big)\\
        &-C\cdot v_{\epsilon}(x)v_{\epsilon}(y)\cdot\chi_{\mathcal{C}_{2r}}(y)\big(1-\chi_{\mathcal{C}_{4r}}(x)\big),
    \end{align*}
    Therefore, we have the following lower bound for $I_{1}$:
    \begin{equation*}
        I_{1}\geq\frac{1}{2}\big[\eta v_{\epsilon}\big]_{H^{s}(\mathbb{R}^{n})}^{2}-C\int_{x\in\mathcal{C}_{2r}}\int_{y\notin\mathcal{C}_{4r}}\frac{|v_{\epsilon}(x)|\cdot|v_{\epsilon}(y)|}{|x-y|^{n+2s}}dxdy.
    \end{equation*}
    For $(x,y)\in\mathcal{C}_{2r}\times(\mathcal{C}_{4r})^{c}$, one has $|x-y|\sim|y|$. Therefore, by taking $\delta=\delta(n,s,L)$ small enough,
    \begin{align*}
        \int_{x\in\mathcal{C}_{2r}}\int_{y\notin\mathcal{C}_{4r}}\frac{|v_{\epsilon}(x)|\cdot|v_{\epsilon}(y)|}{|x-y|^{n+2s}}dxdy\leq&C\int_{\mathcal{C}_{2r}}|v_{\epsilon}(x)|dx\cdot\int_{y\notin\mathcal{C}_{4r}}\frac{|v_{\epsilon}(y)|}{|y|^{n+2s}}dy\\
        \leq&\frac{\delta}{r^{2}}\|v_{\epsilon}\|_{L^{2}(\mathcal{C}_{2r})}^{2}+\frac{Cr^{n+2}}{\delta}\Big(\int_{y\notin\mathcal{C}_{4r}}\frac{|v_{\epsilon}(y)|}{|y|^{n+2s}}dy\Big)^{2}.
    \end{align*}
    In conclusion, we have
    \begin{equation*}
        I_{1}\geq-\frac{\delta}{r^{2}}\big\|v_{\epsilon}\big\|_{L^{2}(\mathcal{C}_{2r})}^{2}-\frac{Cr^{n+2}}{\delta}\Big(\int_{x\notin\mathcal{C}_{4r}}\frac{|v_{\epsilon}(x)|}{|x|^{n+2s}}dx\Big)^{2}.
    \end{equation*}

    Using the same method as in Lemma~\ref{lem. caccioppoli, a priori}, we have
    \begin{equation*}
        I_{2}\leq\frac{1}{100}\big[v_{\epsilon}\big]_{H^{1}(\mathcal{C}_{2r}^{+})}^{2}+\frac{\delta}{r^{2}}\big\|v_{\epsilon}\big\|_{L^{2}(\mathcal{C}_{2r})}^{2}+C r^{2-2s}\big[f\big]_{H^{s}(\mathcal{C}_{2r}^{+})}^{2}.
    \end{equation*}

    Summarizing all estimates obtained above gives that
    \begin{equation*}
        [v_{\epsilon}]_{H^{1}(\mathcal{C}_{2r})}^{2}\leq C\cdot\Big\{\frac{\delta}{r^{2}}\|v_{\epsilon}\|_{L^{2}(\mathcal{C}_{2r})}^{2}+\frac{r^{n+2}}{\delta}\Big(\int_{x\notin\mathcal{C}_{4r}}\frac{|v_{\epsilon}(x)|}{|x|^{n+2s}}dx\Big)^{2}+r^{2-2s}[f]_{H^{s}(\mathcal{C}_{2r}^{+})}^{2}\Big\}.
    \end{equation*}
    Since $v_{\epsilon}=0$ on $\partial\mathcal{C}_{2r}$, it follows from the Poincar\'{e} inequality that
    \begin{equation*}
        C\cdot\frac{\delta}{r^{2}}\|v_{\epsilon}\|_{L^{2}(\mathcal{C}_{2r})}^{2}\leq\frac{1}{100}[v_{\epsilon}]_{H^{1}(\mathcal{C}_{2r})}^{2},\quad\mbox{given that }\delta(n,s,L)\mbox{ is small}.
    \end{equation*}
Therefore,
 \begin{equation*}
        [v_{\epsilon}]_{H^{1}(\mathcal{C}_{2r})}^{2}\leq C\cdot\Big\{r^{n+2}\Big(\int_{x\notin\mathcal{C}_{4r}}\frac{|v_{\epsilon}(x)|}{|x|^{n+2s}}dx\Big)^{2}+r^{2-2s}[f]_{H^{s}(\mathcal{C}_{2r}^{+})}^{2}\Big\}.
    \end{equation*}
    By sending $\epsilon\to0$, the proof of the estimate for $v_{+}$ is finished. Similarly, one verifies the estimate for $v_{-}$, finishing the proof of Lemma \ref{lem. caccioppoli, 0 exterior condition}.
\end{proof}

\subsection{Hardy inequality}
\begin{lemma}\label{lem. Hardy inequality 3.5}
    For any $w\in H^{1}(\mathcal{C}_{r})$ with $w\equiv0$ in $\mathcal{C}_{r}^{-}$, we have
    $$\int_{\mathcal{C}_{r}^{+}}|w|^{2}dx\leq4r^{2}\int_{\mathcal{C}_{r}^{+}}|\nabla w|^{2}dx.
    $$
\end{lemma}
\begin{proof}
For any $x=(x',x_{n})\in \mathcal{C}_{r}^{+}$, there exists $x_{0}=(x',g(x')-\frac{r}{2})\in\mathcal{C}_{r}^{-}$, such that $w(x_{0})=0$ and 
$$w(x)=w(x)-w(x_{0})=\int_{g(x')-\frac{r}{2}}^{x_{n}}\frac{\partial}{\partial t}w(x',t)dt=\int_{g(x')}^{x_{n}}\frac{\partial}{\partial t}w(x',t)dt.
$$
Hence 
$$|w(x)|\leq \left|\int_{g(x')}^{x_{n}}\frac{\partial}{\partial t}w(x',t)dt\right|\leq \int_{g(x')}^{g(x')+r}|\nabla w|dx_{n}.
$$
It follows that
\begin{equation*}
\int_{g(x')}^{g(x')+r}|w|dx_{n}\leq \int_{g(x')}^{g(x')+r}\left(\int_{g(x')}^{g(x')+r}|\nabla w|dx_{n}\right)dx_{n}\\
\leq r\int_{g(x')}^{g(x')+r}|\nabla w|dx_{n}.
\end{equation*}
Then we integrate the above inequality on $|x'|<r$, and obtain that
\begin{equation*}
\int_{\mathcal{C}_{r}^{+}}|w|dx=\int_{|x'|<r}\int_{g(x')}^{g(x')+r}|w|dx_{n}dx'\leq r\int_{|x'|<r}\int_{g(x')}^{g(x')+r}|\nabla w|dx_{n}dx'=r\int_{\mathcal{C}_{r}^{+}}|\nabla w|dx.
\end{equation*}

Finally, substituting $w$ by $w^{2}$ and applying the H\"{o}lder inequality yields that
\begin{equation*}
    \int_{\mathcal{C}_{r}^{+}}|w|^{2}dx\leq2r\int_{\mathcal{C}_{r}^{+}}|w|\cdot|\nabla w|dx\leq2r\left(\int_{\mathcal{C}_{r}^{+}}|w|^{2}dx\right)^{\frac{1}{2}}\left(\int_{\mathcal{C}_{r}^{+}}|\nabla w|^{2}dx\right)^{\frac{1}{2}}.
\end{equation*}
This completes the proof of Lemma~\ref{lem. Hardy inequality 3.5}.
\end{proof}

\section{Schauder estimate}\label{sec. Schauder estimate}
Our method follows the recent Schauder estimate approach developed in \cite{DS25,GLZ26}. The idea is to treat the classical BHP (see Theorem~\ref{thm. classical BHP} or \cite{K72}) as the model case and perturb on it. Through a Campanato iteration, one gets the BHP for perturbed equations.
\subsection{Outline of the Schauder estimate}
We will conduct the Campanato iteration in the following way:
\begin{itemize}
    \item We let $\rho\in(0,1)$ be sufficiently small, and let $r_{k}=\rho^{k}R$.
    \item We use $a_{k}H(x)$ to approximate $u(x)$ in $\mathcal{C}_{r_{k}}$, where $a_{k}\in\mathbb{R}_{+}$. We let $a_{0}=0$, and other $a_{k}$'s are yet to be decided.
    \item Let $h_{k}$ be the harmonic replacement of $u(x)$ in $\mathcal{C}_{r_{k}/4}$, i.e.:
    \begin{equation}\label{eq. Dirichlet problem}
        \left\{\begin{aligned}
            &\Delta h_{k}=0&\mbox{in }&\mathcal{C}_{r_{k}/4}^{+},\\
            &h_{k}=u&\mbox{on }&\partial\mathcal{C}_{r_{k}/4}^{+}.
        \end{aligned}\right.
    \end{equation}
    \item For each $k\geq0$, let $a_{k+1}$ be defined as the following limit (existence of which is guaranteed by Theorem~\ref{thm. classical BHP} or \cite{K72}):
    \begin{equation*}
        a_{k+1}:=\lim_{x\to0}\frac{h_{k}(x)}{H(x)}.
    \end{equation*}
    \item Let us denote
    \begin{equation*}
        \epsilon_{k}=\big\|u-a_{k}H\big\|_{L^{2}(\mathcal{C}_{r_{k}})}^{2}\quad\mbox{and }T_{k}=\|H\|_{L^{2}(\mathcal{C}_{r_{k}})}^{2}.
    \end{equation*}
\end{itemize}
\subsection{Analysis of the Dirichlet problem}
\begin{lemma}\label{lem. hk-akH_L2}
    There exists a constant $C=C(n,s,L)$, such that for all $k\geq0$,
    \begin{equation*}
        \big\|h_{k}-a_{k}H\big\|_{L^{2}(\mathcal{C}_{r_{k}/4}^{+})}^{2}\leq C\cdot\Big\{\epsilon_{k}+r_{k}^{n+4}\Big(\int_{x\notin\mathcal{C}_{r_{k}}}\frac{u(x)}{|x|^{n+2s}}dx\Big)^{2}+r_{k}^{4-4s}a_{k}^{2}T_{k}\Big\}.
    \end{equation*}
\end{lemma}
\begin{proof}
    \textbf{Step 1: Decomposition of the estimate.} Let
    \begin{equation*}
        \widetilde{H}_{k}=a_{k}H\cdot\chi_{\mathcal{C}_{r_{k}}^{+}}\quad\mbox{and }v(x):=\widetilde{H}_{k}-u.
    \end{equation*}
    Since
    \begin{equation*}
        \left\{\begin{aligned}
            &\Delta(a_{k}H-h_{k})=0&\mbox{in }&\mathcal{C}_{r_{k}/4}^{+},\\
            &(a_{k}H-h_{k})=v&\mbox{on }&\partial\mathcal{C}_{r_{k}/4}^{+},
        \end{aligned}\right.
    \end{equation*}\
    we must have $\big\|\nabla(h_{k}-a_{k}H)\big\|_{L^{2}(\mathcal{C}_{r_{k}/4}^{+})}\leq\big\|\nabla v\big\|_{L^{2}(\mathcal{C}_{r_{k}/4}^{+})}$. By Lemma \ref{lem. Hardy inequality 3.5}, we obtain that
    \begin{equation}\label{(h_k-a_k*H)}
        \big\|h_{k}-a_{k}H\big\|_{L^{2}(\mathcal{C}_{r_{k}/4}^{+})}^{2}\leq4r_{k}^{2}\|\nabla(h_{k}-a_{k}H)\|_{L^{2}(\mathcal{C}_{r_{k}/4}^{+})}^{2}\leq4r_{k}^{2}\|\nabla v\|_{L^{2}(\mathcal{C}_{r_{k}/4}^{+})}^{2}.
    \end{equation}
    Therefore, it suffices to estimate the energy of $v$. First, it is easy to see that
    \begin{equation}\label{eq. v=u-H_k basic information}
        \|v\|_{L^{2}(\mathcal{C}_{r_{k}}^{+})}^{2}=\epsilon_{k}\quad\mbox{and }v\equiv-u\mbox{ in }\mathbb{R}^{n}\setminus\mathcal{C}_{r_{k}}.
    \end{equation}
    Let $\eta\geq0$ be a smooth cut-off function satisfying
    \begin{equation}\label{eq. 4.1+6.1 eta}
        \eta\equiv1\mbox{ in }\mathcal{C}_{\frac{3}{4}r_{k}},\quad\eta\equiv0\mbox{ in }\mathbb{R}^{n}\setminus\mathcal{C}_{r_{k}},\quad|\nabla\eta|\leq\frac{C}{r_{k}}.
    \end{equation}
    Notice that $(-\Delta)^{s}v-\Delta v=(-\Delta)^{s}\widetilde{H}_{k}$ in $\mathcal{C}_{r_{k}/2}^{+}$, then applying Lemma~\ref{lem. caccioppoli, a priori} implies
    \begin{align*}
        \|\nabla v\|_{L^{2}(\mathcal{C}_{r_{k}/4}^{+})}^{2}\leq&C\cdot\Big\{r_{k}^{-2}\|v\|_{L^{2}(\mathcal{C}_{r_{k}/2}^{+})}^{2}+r_{k}^{n+2}\Big(\int_{x\notin\mathcal{C}_{r_{k}/2}}\frac{|v(x)|}{|x|^{n+2s}}dx\Big)^{2}\\
        &+r_{k}^{2-2s}\big[\eta\widetilde{H}_{k}\big]_{H^{s}(\mathcal{C}_{r_{k}/2}^{+})}^{2}+r_{k}^{2-2s}\big[(1-\eta)\widetilde{H}_{k}\big]_{H^{s}(\mathcal{C}_{r_{k}/2}^{+})}^{2}\Big\},
    \end{align*}
    where we have decomposed the $H^{s}$ semi-norm of $\widetilde{H}_{k}$ into the $H^{s}$ semi-norms of $\eta\widetilde{H}_{k}$ and $(1-\eta)\widetilde{H}_{k}$, respectively. Therefore, using \eqref{eq. v=u-H_k basic information}, combining with \eqref{(h_k-a_k*H)}, one has
    \begin{align*}
        \big\|h_{k}-a_{k}H\big\|_{L^{2}(\mathcal{C}_{r_{k}/4}^{+})}^{2}\leq&C\cdot\Big\{\epsilon_{k}+r_{k}^{n+4}\Big(\int_{x\notin\mathcal{C}_{r_{k}/2}}\frac{|v(x)|}{|x|^{n+2s}}dx\Big)^{2}\\
        &+r_{k}^{4-2s}\big[\eta\widetilde{H}_{k}\big]_{H^{s}(\mathcal{C}_{r_{k}}^{+})}^{2}+r_{k}^{4-2s}\big[(1-\eta)\widetilde{H}_{k}\big]_{H^{s}(\mathcal{C}_{r_{k}/2}^{+})}^{2}\Big\}.
    \end{align*}

    \textbf{Step 2: Estimate of the tail term.} Applying \eqref{eq. v=u-H_k basic information} and the Cauchy-Schwarz inequality implies that
    \begin{equation*}
        r_{k}^{n+4}\left(\int_{x\notin\mathcal{C}_{r_{k}/2}}\frac{|v(x)|}{|x|^{n+2s}}dx\right)^{2}\leq Cr_{k}^{4-4s}\epsilon_{k}+Cr_{k}^{n+4}\left(\int_{x\notin\mathcal{C}_{r_{k}}}\frac{|u(x)|}{|x|^{n+2s}}dx\right)^{2}.
    \end{equation*}
    
    \textbf{Step 3: Estimate of $\eta\widetilde{H}_{k}$.} Since $\eta\widetilde{H}_{k}$ is supported inside $\mathcal{C}_{r_{k}}$, applying the Sobolev embedding $H^{1}\hookrightarrow H^{s}$ and the standard Caccioppoli inequality for $\widetilde{H}_{k}(x)$ (which is sub-harmonic in $\mathcal{C}_{r_{k}}$) yields that
    \begin{equation*}
        r_{k}^{4-2s}[\eta\widetilde{H}_{k}]_{H^{s}(\mathcal{C}_{r_{k}}^{+})}^{2}\leq Cr_{k}^{6-4s}[\eta\widetilde{H}_{k}]_{H^{1}(\mathcal{C}_{r_{k}}^{+})}^{2}\leq C r_{k}^{4-4s}\cdot\|\widetilde{H}_{k}\|_{L^{2}(\mathcal{C}_{r_{k}}^{+})}^{2}=C r_{k}^{4-4s}\cdot a_{k}^{2}T_{k}.
    \end{equation*}

    \textbf{Step 4: Estimate of $(1-\eta)\widetilde{H}_{k}$.} One can quickly verify that
    \begin{equation*}
        (1-\eta)\widetilde{H}_{k}=\left\{\begin{aligned}
            &0&\mbox{in }&\mathcal{C}_{\frac{3}{4}r_{k}},\\
            &(1-\eta)\cdot a_{k} H&\mbox{in }&\mathcal{C}_{r_{k}}\setminus\mathcal{C}_{\frac{3}{4}r_{k}}.
        \end{aligned}\right.
    \end{equation*}
    In particular, for $x\in\mathcal{C}_{r_{k}/2}^{+}$, one always has that
    \begin{equation*}
        \Big|\big(1-\eta(x)\big)\widetilde{H}_{k}(x)-\big(1-\eta(y)\big)\widetilde{H}_{k}(y)\Big|^{2}\leq a_{k}^{2}|H(y)|^{2}\cdot\chi_{\mathcal{C}_{r_{k}}\setminus\mathcal{C}_{\frac{3}{4}r_{k}}}(y).
    \end{equation*}
    Therefore,
    \begin{equation*}
        r_{k}^{4-2s}\big[(1-\eta)\widetilde{H}_{k}\big]_{H^{s}(\mathcal{C}_{r_{k}/2}^{+})}^{2}\leq r_{k}^{4-2s}\int_{x\in\mathcal{C}_{r_{k}/2}^{+},y\in\mathcal{C}_{r_{k}}\setminus\mathcal{C}_{\frac{3}{4}r_{k}}}\frac{a_{k}^{2}|H(y)|^{2}}{|x-y|^{n+2s}}dydx.
    \end{equation*}
    Since $|x-y|\sim r_{k}$ for $(x,y)\in\mathcal{C}_{r_{k}/2}^{+}\times(\mathcal{C}_{r_{k}}\setminus\mathcal{C}_{\frac{3}{4}r_{k}})$, we then have
    \begin{equation*}
        r_{k}^{4-2s}\big[(1-\eta)\widetilde{H}_{k}\big]_{H^{s}(\mathcal{C}_{r_{k}/2}^{+})}^{2}\leq C r_{k}^{4-4s}\cdot a_{k}^{2}T_{k}.
    \end{equation*}
    
    \textbf{Step 5: Ending statement.} By summarizing the previously obtained estimate and using the assumption $r_{k}\leq1$, we get the desired estimate in Lemma~\ref{lem. hk-akH_L2}.
\end{proof}
\begin{lemma}\label{lem. h_k-u L2 estimate}
    There exists a constant $C=C(n,s,L)$, such that for all $k\geq0$,
    \begin{equation*}
        \big\|h_{k}-u\big\|_{L^{2}(\mathcal{C}_{r_{k}/4}^{+})}^{2}\leq C\Big\{r_{k}^{4-4s}\|u\|_{L^{2}(\mathcal{C}_{r_{k}}^{+})}^{2}+r_{k}^{n+4}\Big(\int_{x\notin\mathcal{C}_{r_{k}}}\frac{|u(x)|}{|x|^{n+2s}}dx\Big)^{2}\Big\}.
    \end{equation*}
\end{lemma}
\begin{proof}
    \textbf{Step 1: Decomposition.} Let
    \begin{equation*}
        \widetilde{h}_{k}(x)=h_{k}(x)\cdot\chi_{\mathcal{C}_{r_{k}/4}^{+}}+u(x)\cdot\chi_{\mathcal{C}_{r_{k}}^{+}\setminus\mathcal{C}_{r_{k}/4}^{+}}\quad\mbox{and }v=\widetilde{h}_{k}-u.
    \end{equation*}
    It then follows from \eqref{eq. Dirichlet problem} that $v$ satisfies
    \begin{equation*}
        \left\{\begin{aligned}
            &(-\Delta)^{s}v-\Delta v=(-\Delta)^{s}\widetilde{h}_{k}&\mbox{in }&\mathcal{C}_{r_{k}/4}^{+},\\
            &v=0&\mbox{in }&\mathcal{C}_{r_{k}}\setminus\mathcal{C}_{r_{k}/4}^{+}\\
            &v=-u&\mbox{in }&\mathbb{R}^{n}\setminus\mathcal{C}_{r_{k}}.
        \end{aligned}\right.
    \end{equation*}
    By Lemma~\ref{lem. caccioppoli, 0 exterior condition} with $r=r_{k}/4$ and by Lemma~\ref{lem. Hardy inequality 3.5}, we have
    \begin{equation*}
        \|v\|_{L^{2}(\mathcal{C}_{r_{k}/4}^{+})}^{2}\leq C r_{k}^{2}\cdot\|\nabla v\|_{L^{2}(\mathcal{C}_{r_{k}/4}^{+})}^{2}\leq C r_{k}^{4-2s}\cdot\big[\widetilde{h}_{k}\big]_{H^{s}(\mathcal{C}_{r_{k}/4}^{+})}^{2}+C r_{k}^{n+4}\Big(\int_{x\notin\mathcal{C}_{r_{k}}}\frac{|u(x)|}{|x|^{n+2s}}dx\Big)^{2}.
    \end{equation*}
    Then, it suffices to estimate $[\widetilde{h}_{k}]_{H^{s}(\mathcal{C}_{r_{k}/4}^{+})}^{2}$. To achieve this, we let $\eta\geq0$ be a smooth cut-off function satisfying
    \begin{equation}\label{eq. eta in lem 4.2}
        \eta\equiv1\mbox{ in }\mathcal{C}_{r_{k}/2},\quad\eta\equiv0\mbox{ in }\mathbb{R}^{n}\setminus\mathcal{C}_{\frac{3}{4}r_{k}},\quad|\nabla\eta|\leq\frac{C}{r_{k}}.
    \end{equation}
    Then, we make the following further decomposition:
    \begin{align*}
        \|v\|_{L^{2}(\mathcal{C}_{r_{k}/4}^{+})}^{2}\leq&C r_{k}^{4-2s}\cdot\Big(\big[\eta\widetilde{h}_{k}\big]_{H^{s}(\mathcal{C}_{r_{k}/4}^{+})}^{2}+\big[(1-\eta)\widetilde{h}_{k}\big]_{H^{s}(\mathcal{C}_{r_{k}/4}^{+})}^{2}\Big)\\
        &+C r_{k}^{n+4}\Big(\int_{x\notin\mathcal{C}_{r_{k}}}\frac{|u(x)|}{|x|^{n+2s}}dx\Big)^{2}.
    \end{align*}
    Notice that we have $\displaystyle\Big(\int_{x\notin\mathcal{C}_{r_{k}}}\frac{|u_{-}(x)|}{|x|^{n+2s}}dx\Big)^{2}=0$ as $u\geq0$ everywhere.
    
    \textbf{Step 2: Estimate of $\eta\widetilde{h}_{k}$.} Since $\eta\widetilde{h}_{k}$ is supported inside $\mathcal{C}_{r_{k}}$ and since $\eta\equiv1$ in $\mathcal{C}_{r_{k}/4}^{+}$, applying the Sobolev embedding $H^{1}\hookrightarrow H^{s}$ yields that
    \begin{equation*}
        \big[\eta\widetilde{h}_{k}\big]_{H^{s}(\mathcal{C}_{r_{k}/4}^{+})}^{2}\leq C r_{k}^{2-2s}[\eta\widetilde{h}_{k}]_{H^{1}(\mathcal{C}_{r_{k}}^{+})}^{2}=C r_{k}^{2-2s}\Big(\|\nabla h_{k}\|_{L^{2}(\mathcal{C}_{r_{k}/4}^{+})}^{2}+\|\nabla(\eta u)\|_{L^{2}(\mathcal{C}_{r_{k}}^{+}\setminus\mathcal{C}_{r_{k}/4}^{+})}^{2}\Big).
    \end{equation*}
    Since $h_{k}$ is the harmonic replacement of $\eta u$ inside $\mathcal{C}_{r_{k}/4}^{+}$, it follows that
    \begin{equation*}
        \|\nabla h_{k}\|_{L^{2}(\mathcal{C}_{r_{k}/4}^{+})}\leq\|\nabla(\eta u)\|_{L^{2}(\mathcal{C}_{r_{k}/4}^{+})}.
    \end{equation*}
    Therefore, applying Lemma~\ref{lem. caccioppoli, a priori} (with $f\equiv0$) yields that
    \begin{align*}
        \big[\eta\widetilde{h}_{k}\big]_{H^{s}(\mathcal{C}_{r_{k}/4}^{+})}^{2}\leq&Cr_{k}^{2-2s}\|\nabla(\eta u)\|_{L^{2}(\mathcal{C}_{r_{k}}^{+})}^{2}\leq Cr_{k}^{2-2s}\Big(\|\nabla u\|_{L^{2}(\mathcal{C}_{\frac{3}{4}r_{k}}^{+})}^{2}+r_{k}^{-2}\|u\|_{L^{2}(\mathcal{C}_{\frac{3}{4}r_{k}}^{+})}^{2}\Big)\\
        \leq&Cr_{k}^{2-2s}\cdot\Big\{r_{k}^{-2}\|u\|_{L^{2}(\mathcal{C}_{r_{k}}^{+})}^{2}+r_{k}^{n+2}\Big(\int_{x\notin\mathcal{C}_{r_{k}}}\frac{|u(x)|}{|x|^{n+2s}}dx\Big)^{2}\Big\}.
    \end{align*}
    Moreover, it follows from Lemma~\ref{lem. tail estimate} that
    \begin{equation*}
        \int_{x\notin\mathcal{C}_{r_{k}}}\frac{|u(x)|}{|x|^{n+2s}}dx\leq\frac{C}{r_{k}^{2}}\inf_{|y-\frac{r_{k}}{2}\vec{e}_{n}|\leq\frac{r_{k}}{2\sqrt{L^{2}+1}}} u(y)\leq C r_{k}^{-\frac{n}{2}-2}\|u\|_{L^{2}(\mathcal{C}_{r_{k}}^{+})},
    \end{equation*}
    so we have
    \begin{equation*}
        \big[\eta\widetilde{h}_{k}\big]_{H^{s}(\mathcal{C}_{r_{k}/4}^{+})}^{2}\leq Cr_{k}^{-2s}\cdot\|u\|_{L^{2}(\mathcal{C}_{r_{k}}^{+})}^{2}.
    \end{equation*}
    
    \textbf{Step 3: Estimate of $(1-\eta)\widetilde{h}_{k}$.} One can quickly verify that
    \begin{equation*}
        (1-\eta)\widetilde{h}_{k}\equiv(1-\eta)u\cdot\chi_{\mathcal{C}_{r_{k}}\setminus\mathcal{C}_{r_{k}/2}}.
    \end{equation*}
    Then, one has
    \begin{equation*}
        \Big|\big(1-\eta(x)\big)\widetilde{h}_{k}(x)-\big(1-\eta(y)\big)\widetilde{h}_{k}(y)\Big|^{2}\leq|u(y)|^{2}\cdot\chi_{\mathcal{C}_{r_{k}}\setminus\mathcal{C}_{r_{k}/2}}(y),\quad\mbox{for all }x\in\mathcal{C}_{r_{k}/4}^{+}.
    \end{equation*}
    Therefore,
    \begin{equation*}
        \big[(1-\eta)\widetilde{h}_{k}\big]_{H^{s}(\mathcal{C}_{r_{k}/4}^{+})}^{2}\leq\int_{x\in\mathcal{C}_{r_{k}/4}^{+},y\in\mathcal{C}_{r_{k}}\setminus\mathcal{C}_{r_{k}/2}}\frac{|u(y)|^{2}}{|x-y|^{n+2s}}dydx.
    \end{equation*}
    Since $|x-y|\sim r_{k}$ for $(x,y)\in\mathcal{C}_{r_{k}/4}^{+}\times(\mathcal{C}_{r_{k}}\setminus\mathcal{C}_{r_{k}/2})$, we have
    \begin{equation*}
        \big[(1-\eta)\widetilde{h}_{k}\big]_{H^{s}(\mathcal{C}_{r_{k}/4}^{+})}^{2}\leq Cr_{k}^{-2s}\cdot\|u\|_{L^{2}(\mathcal{C}_{r_{k}}^{+})}^{2}.
    \end{equation*}

    Summarizing all estimates above gives the desired estimate.
\end{proof}

Next, we provide the following estimate regarding the error between $h_{k}$ and $a_{k}H$.
\begin{lemma}\label{lem. cor of standard BHP}
    Let $\alpha$ be the exponent provided by Theorem~\ref{thm. classical BHP}. Then, there exists a constant $C=C(n,s,L,\alpha)$, such that for all $k\geq0$,
    \begin{equation*}
        |a_{k+1}-a_{k}|\leq C\Big\{\frac{\epsilon_{k}}{T_{k}}+\frac{r_{k}^{n+4}}{T_{k}}\Big(\int_{x\notin\mathcal{C}_{r_{k}}}\frac{|u(x)|}{|x|^{n+2s}}dx\Big)^{2}+r_{k}^{4-4s}a_{k}^{2}\Big\}^{\frac{1}{2}}.
    \end{equation*}
    Moreover,
    \begin{equation*}
        \rho^{-2\alpha}\Big\|\frac{h_{k}}{H}-a_{k+1}\Big\|_{L^{\infty}(\mathcal{C}_{r_{k+1}}^{+})}^{2}\leq C\Big\{\frac{\epsilon_{k}}{T_{k}}+\frac{r_{k}^{n+4}}{T_{k}}\Big(\int_{x\notin\mathcal{C}_{r_{k}}}\frac{|u(x)|}{|x|^{n+2s}}dx\Big)^{2}+r_{k}^{4-4s}a_{k}^{2}\Big\}.
    \end{equation*}
\end{lemma}
\begin{proof}
    Since we have set $\displaystyle a_{k+1}:=\lim_{x\to0}\frac{h_{k}(x)}{H(x)}$, it follows that
    \begin{eqnarray*}
        a_{k+1}-a_{k}=\lim_{x\to0}\frac{h_{k}(x)-a_{k}H(x)}{H(x)}.
    \end{eqnarray*}
    Since $h_{k}-a_{k}H$ is harmonic in $\mathcal{C}_{r_{k}/{4}}^{+}$ and $h_{k}-a_{k}H\equiv0$ in $\mathcal{C}_{r_{k}/4}^{-}$, applying Corollary~\ref{cor. L2 BHP} to $h_{k}-a_{k}H$ implies that
    \begin{equation*}
        |a_{k+1}-a_{k}|\leq C\cdot\frac{\big\|h_{k}-a_{k}H\big\|_{L^{2}(\mathcal{C}_{r_{k}/4}^{+})}}{\|H\|_{L^{2}(\mathcal{C}_{r_{k}}^{+})}},
    \end{equation*}
    and that
    \begin{equation*}
        \rho^{-2\alpha}\cdot\Big\|\frac{h_{k}}{H}-a_{k+1}\Big\|_{L^{\infty}(\mathcal{C}_{r_{k+1}}^{+})}^{2}\leq\sup_{t\leq r_{k}/8}\left(\frac{r_{k}^{\alpha}}{t^{\alpha}}\cdot\Big\|\frac{h_{k}}{H}-a_{k+1}\Big\|_{L^{\infty}(\mathcal{C}_{t}^{+})}\right)\lesssim\frac{\|h_{k}-a_{k}H\|_{L^{2}(\mathcal{C}_{r_{k}/4}^{+})}}{\|H\|_{L^{2}(\mathcal{C}_{r_{k}}^{+})}}.
    \end{equation*}
    Applying Lemma~\ref{lem. hk-akH_L2} to the right-hand side gives the desired estimates of Lemma~\ref{lem. cor of standard BHP}.
\end{proof}

Finally, we provide the following estimate regarding how the error $\epsilon_{k}$ is updated.
\begin{lemma}\label{lem. error update}
    Let $\alpha$ be the exponent provided by Theorem~\ref{thm. classical BHP}. Then, there exists a constant $C=C(n,s,L,\alpha)$, such that for all $k\geq0$, one has
    \begin{align*}
        \frac{\epsilon_{k+1}}{T_{k+1}}\leq&C r_{k}^{4-4s}\frac{\|u\|_{L^{2}(\mathcal{C}_{r_{k}}^{+})}^{2}}{T_{k+1}}+C\rho^{2\alpha}\Big(\frac{\epsilon_{k}}{T_{k}}+r_{k}^{4-4s}a_{k}^{2}\Big)\\
        &+C\Big(\rho^{2\alpha}+\frac{T_{k}}{T_{k+1}}\Big)\cdot\frac{r_{k}^{n+4}}{T_{k}}\cdot\Big(\int_{x\notin\mathcal{C}_{r_{k}}}\frac{|u(x)|}{|x|^{n+2s}}dx\Big)^{2}.
    \end{align*}
\end{lemma}
\begin{proof}
    Notice that one has the following decomposition for $\epsilon_{k+1}$
    \begin{align*}
        \epsilon_{k+1}=&\big\|u-a_{k+1}H\big\|_{L^{2}(\mathcal{C}_{r_{k+1}}^{+})}^{2}\leq2\big\|h_{k}-u\big\|_{L^{2}(\mathcal{C}_{r_{k+1}}^{+})}^{2}+2\big\|h_{k}-a_{k+1}H\big\|_{L^{2}(\mathcal{C}_{r_{k+1}}^{+})}^{2}\\
        \leq&2\big\|h_{k}-u\big\|_{L^{2}(\mathcal{C}_{r_{k}/4}^{+})}^{2}+2\Big\|\frac{h_{k}}{H}-a_{k+1}\Big\|_{L^{\infty}(\mathcal{C}_{r_{k+1}}^{+})}^{2}\cdot T_{k+1}.
    \end{align*}
    Applying Lemma~\ref{lem. h_k-u L2 estimate} to the first term and applying Lemma~\ref{lem. cor of standard BHP} to the second term gives
    \begin{align*}
        \frac{\epsilon_{k+1}}{T_{k+1}}\leq&\frac{C}{T_{k+1}}\Big\{r_{k}^{4-4s}\|u\|_{L^{2}(\mathcal{C}_{r_{k}}^{+})}^{2}+r_{k}^{n+4}\Big(\int_{x\notin\mathcal{C}_{r_{k}}}\frac{|u(x)|}{|x|^{n+2s}}dx\Big)^{2}\Big\}\\
        &+C\rho^{2\alpha}\Big\{\frac{\epsilon_{k}}{T_{k}}+\frac{r_{k}^{n+4}}{T_{k}}\Big(\int_{x\notin\mathcal{C}_{r_{k}}}\frac{|u(x)|}{|x|^{n+2s}}dx\Big)^{2}+r_{k}^{4-4s}a_{k}^{2}\Big\}.
    \end{align*}
    Then, after reordering terms, we get the desired estimate for $\epsilon_{k+1}$.
\end{proof}
\subsection{Convergence of the coefficients.}
In this section, we let $(K,\beta)$ be the constants in \eqref{eq. growth rate of H is 1.9}. Under the assumption \eqref{eq. growth rate of H is 1.9}, we get the following implications from the previous section.

Below is a corollary of Lemma~\ref{lem. cor of standard BHP}.
\begin{corollary}\label{cor. corollary of 4.3}
    Let $\alpha=\alpha(n,L)$ be the exponent provided by Theorem~\ref{thm. classical BHP}, and assume that \eqref{eq. growth rate of H is 1.9} holds. Fix a constant $\epsilon=\epsilon(s,\beta)$ such that
    \begin{equation*}
        \max\{2\beta-4s,0\}<\epsilon<4-4s.
    \end{equation*}
    Then, there exists a constant $C=C(n,s,L,K,\beta)$, such that for all $k\geq0$, one has
    \begin{equation*}
        |a_{k+1}-a_{k}|\leq C\Big\{\frac{\epsilon_{k}}{T_{k}}+r_{k}^{4-4s}a_{k}^{2}+\rho^{k(4-2\beta)}\big(a_{0}^{2}+\frac{\epsilon_{0}}{T_{0}}\big)+r_{k}^{4-4s-\epsilon}\frac{R^{\epsilon}}{\rho^{n+2\beta}}\cdot\max_{0\leq i\leq k}\big(a_{i}^{2}+\frac{\epsilon_{i}}{T_{i}}\big)\Big\}^{\frac{1}{2}}.
    \end{equation*}
\end{corollary}
\begin{proof}
    It suffices to estimate the tail term in Lemma~\ref{lem. cor of standard BHP}. Let us write for $k\geq1$,
    \begin{equation*}
        \frac{r_{k}^{n+4}}{T_{k}}\Big(\int_{x\notin\mathcal{C}_{r_{k}}}\frac{|u(x)|}{|x|^{n+2s}}dx\Big)^{2}\leq2\frac{r_{k}^{n+4}}{T_{k}}\Big(\int_{x\notin\mathcal{C}_{R}}\frac{|u(x)|}{|x|^{n+2s}}dx\Big)^{2}+2\frac{r_{k}^{n+4}}{T_{k}}\Big(\int_{\mathcal{C}_{R}\setminus\mathcal{C}_{r_{k}}}\frac{|u(x)|}{|x|^{n+2s}}dx\Big)^{2}.
    \end{equation*}
    
    For the first tail term, applying Corollary~\ref{cor. L2 version of subqudratic growth} and Lemma~\ref{lem. equivalence in upper cylinder purely harmonic} yields that
    \begin{equation*}
        T_{k}\geq c\cdot T_{0}\cdot\big(\frac{r_{k}}{r_{0}}\big)^{n+2\beta}\geq c\cdot \frac{r_{k}^{n+2\beta}}{R^{2\beta}}\cdot H(R\vec{e}_{n})^{2},
    \end{equation*}
    so we have
    \begin{equation*}
        \frac{r_{k}^{n+4}}{T_{k}}\Big(\int_{x\notin\mathcal{C}_{R}}\frac{|u(x)|}{|x|^{n+2s}}dx\Big)^{2}\leq C\cdot\frac{r_{k}^{4-2\beta}R^{2\beta}}{H(R\vec{e}_{n})^{2}}\cdot\Big(\int_{x\notin\mathcal{C}_{R}}\frac{|u(x)|}{|x|^{n+2s}}dx\Big)^{2}.
    \end{equation*}
    By Lemma~\ref{lem. tail estimate}, we further have
    \begin{equation*}
        \int_{x\notin\mathcal{C}_{R}}\frac{|u(x)|}{|x|^{n+2s}}dx\leq\frac{C}{R^{2}}\inf_{x\in B_{\frac{R}{4\sqrt{L^{2}+1}}}(\frac{R}{2}\vec{e}_{n})}u(x)\leq\frac{C}{R^{\frac{n}{2}+2}}\|u\|_{L^{2}(\mathcal{C}_{R}^{+})}.
    \end{equation*}
    Therefore, applying Lemma~\ref{lem. equivalence in upper cylinder purely harmonic} gives that
    \begin{align*}
        \frac{r_{k}^{n+4}}{T_{k}}\Big(\int_{x\notin\mathcal{C}_{R}}\frac{|u(x)|}{|x|^{n+2s}}dx\Big)^{2}\leq&C\cdot\frac{r_{k}^{4-2\beta}R^{2\beta}}{H(R\vec{e}_{n})^{2}}\cdot\frac{T_{0}\cdot(a_{0}^{2}+\frac{\epsilon_{0}}{T_{0}})}{R^{n+4}}\leq C\cdot\frac{r_{k}^{4-2\beta}}{R^{4-2\beta}}\cdot(a_{0}^{2}+\frac{\epsilon_{0}}{T_{0}})\\
        =&C\cdot\rho^{k(4-2\beta)}\cdot(a_{0}^{2}+\frac{\epsilon_{0}}{T_{0}}).
    \end{align*}
    
    For the second tail term, applying the Cauchy-Schwarz inequality yields that
    \begin{align*}
        \Big(\int_{\mathcal{C}_{R}\setminus\mathcal{C}_{r_{k}}}\frac{|u(x)|}{|x|^{n+2s}}dx\Big)^{2}\leq&\Big(\int_{\mathcal{C}_{R}\setminus\mathcal{C}_{r_{k}}}\frac{|u(x)|^{2}}{|x|^{n+4s+\epsilon}}dx\Big)\cdot\Big(\int_{\mathcal{C}_{R}\setminus\mathcal{C}_{r_{k}}}\frac{dx}{|x|^{n-\epsilon}}\Big)\\
        \leq&C\cdot R^{\epsilon}\cdot\Big(\sum_{i=1}^{k}r_{i}^{-(n+4s+\epsilon)}\|u\|_{L^{2}(\mathcal{C}_{i-1})}^{2}\Big).
    \end{align*}
    For each $1\leq i\leq k$, we have that
    \begin{equation*}
        \|u\|_{L^{2}(\mathcal{C}_{r_{i-1}})}^{2}\leq2\|a_{i-1}H\|_{L^{2}(\mathcal{C}_{r_{i-1}})}^{2}+2\|u-a_{i-1}H\|_{L^{2}(\mathcal{C}_{r_{i-1}})}^{2}=2\big(a_{i-1}^{2}+\frac{\epsilon_{i-1}}{T_{i-1}}\big)\cdot T_{i-1}.
    \end{equation*}
    By Corollary~\ref{cor. L2 version of subqudratic growth}, one has
    \begin{equation*}
        T_{i-1}\leq C\cdot T_{k}\cdot\big(\frac{r_{i-1}}{r_{k}}\big)^{n+2\beta}=C\cdot T_{k}\cdot\rho^{-(k-i+1)(n+2\beta)}
    \end{equation*}
    Substituting these estimates gives that
    \begin{equation*}
        \frac{r_{k}^{n+4}}{T_{k}}\Big(\int_{\mathcal{C}_{R}\setminus\mathcal{C}_{r_{k}}}\frac{|u(x)|}{|x|^{n+2s}}dx\Big)^{2}\leq C\cdot r_{k}^{n+4}\cdot R^{\epsilon}\cdot\sum_{i=1}^{k}r_{i}^{-(n+4s+\epsilon)}\big(a_{i-1}^{2}+\frac{\epsilon_{i-1}}{T_{i-1}}\big)\rho^{-(k-i+1)(n+2\beta)}.
    \end{equation*}
    Using the fact $\rho\leq\frac{1}{4}$, we have
    \begin{align*}
        \frac{r_{k}^{n+4}}{T_{k}}\Big(\int_{\mathcal{C}_{R}\setminus\mathcal{C}_{r_{k}}}\frac{|u(x)|}{|x|^{n+2s}}dx\Big)^{2}\leq&C\cdot r_{k}^{4-4s-\epsilon}\cdot\frac{R^{\epsilon}}{\rho^{n+2\beta}}\cdot\sum_{i=1}^{k}\rho^{(k-i)(4s+\epsilon-2\beta)}\big(a_{i-1}^{2}+\frac{\epsilon_{i-1}}{T_{i-1}}\big)\\
        \leq&C\cdot r_{k}^{4-4s-\epsilon}\cdot\frac{R^{\epsilon}}{\rho^{n+2\beta}}\cdot\max_{1\leq i\leq k}\big(a_{i-1}^{2}+\frac{\epsilon_{i-1}}{T_{i-1}}\big).
    \end{align*}

    So far, we have seen that
    \begin{equation}\label{eq. tail term in cor 5.1}\frac{r_{k}^{n+4}}{T_{k}}\Big(\int_{x\notin\mathcal{C}_{r_{k}}}\frac{|u(x)|}{|x|^{n+2s}}dx\Big)^{2}
        \leq C\rho^{k(4-2\beta)}\big(a_{0}^{2}+\frac{\epsilon_{0}}{T_{0}}\big)+C r_{k}^{4-4s-\epsilon}\frac{R^{\epsilon}}{\rho^{n+2\beta}}\cdot\max_{0\leq i\leq k-1}\big(a_{i}^{2}+\frac{\epsilon_{i}}{T_{i}}\big).
    \end{equation}
    Substituting such an estimate into Lemma~\ref{lem. cor of standard BHP} and combining with the case $k=0$, we complete the proof of Corollary~\ref{cor. corollary of 4.3}.
\end{proof}
Below is a corollary of Lemma~\ref{lem. error update}.
\begin{corollary}\label{cor. corollary of 4.4}
    Let $\alpha=\alpha(n,L)$ be the exponent provided by Theorem~\ref{thm. classical BHP}, and assume that \eqref{eq. growth rate of H is 1.9} holds. Let $\epsilon=\epsilon(s,\beta)$ be the same constant as in Corollary~\ref{cor. corollary of 4.3}. Then, there exists a constant $C=C(n,s,L,K,\beta)$, such that for all $k\geq0$,
    \begin{align*}
        \frac{\epsilon_{k+1}}{T_{k+1}}\leq&C\frac{r_{k}^{4-4s}}{\rho^{n+2\beta}}\cdot\big(a_{k}^{2}+\frac{\epsilon_{k}}{T_{k}}\big)+C\rho^{2\alpha}\cdot\big(r_{k}^{4-4s}a_{k}^{2}+\frac{\epsilon_{k}}{T_{k}}\big)\\
        &+C\cdot\frac{\rho^{k(4-2\beta)}}{\rho^{n+2\beta}}\cdot\big(a_{0}^{2}+\frac{\epsilon_{0}}{T_{0}}\big)+C\cdot\frac{R^{\epsilon}}{\rho^{2n+4\beta}}\cdot r_{k}^{4-4s-\epsilon}\cdot\max_{0\leq i\leq k}\big(a_{i}^{2}+\frac{\epsilon_{i}}{T_{i}}\big).
    \end{align*}
\end{corollary}
\begin{proof}
    By Corollary~\ref{cor. L2 version of subqudratic growth}, one has
    \begin{equation}\label{eq. T_(k+1) vs T_k}
        T_{k+1}\geq c\cdot T_{k}\cdot\big(\frac{r_{k+1}}{r_{k}}\big)^{n+2\beta}=c\cdot T_{k}\cdot\rho^{n+2\beta}.
    \end{equation}
    This implies
    \begin{equation*}
        \frac{T_{k}}{T_{k+1}}\leq\frac{C}{\rho^{n+2\beta}},\quad\mbox{and }\frac{\|u\|_{L^{2}(\mathcal{C}_{r_{k}}^{+})}^{2}}{T_{k+1}}\leq\frac{a_{k}^{2}T_{k}+\epsilon_{k}}{T_{k+1}}\leq\frac{C}{\rho^{n+2\beta}}\cdot\Big(a_{k}^{2}+\frac{\epsilon_{k}}{T_{k}}\Big).
    \end{equation*}
    Moreover, from the proof of Corollary~\ref{cor. corollary of 4.3}, we already have the estimate \eqref{eq. tail term in cor 5.1} for the tail term. Substituting all estimates above into Lemma~\ref{lem. error update} gives the desired estimate.
\end{proof}
\begin{lemma}\label{lem. convergence of a_k when R is small}
    There exist sufficiently small constants $\rho$ and $R_{0}$, such that if $u$ satisfies \eqref{eq. mixed harmonic} for some $R\leq R_{0}$, then $a_{k}$ is convergent. Moreover, there exist uniform constants $C=C(n,s,L,\beta)$ and $\mu=\mu(n,s,L,K,\beta)>0$, such that
    \begin{equation*}
        a_{k}\leq C,\ |a_{k+1}-a_{k}|\leq C\rho^{k\mu},\mbox{ and }\sqrt{\frac{\epsilon_{k}}{T_{k}}}\leq C\rho^{k\mu},\quad\mbox{for all }k\geq0.
    \end{equation*}
\end{lemma}
\begin{proof}
    Let $\epsilon=\epsilon(s,\beta)$ be the same constant as in Corollary~\ref{cor. corollary of 4.3}, and set
    \begin{equation}\label{eq. mu choice in le4.5}
        \mu=\frac{1}{4}\min\Big\{\alpha,4-2\beta,4-4s-\epsilon,\epsilon\Big\}.
    \end{equation}
    Before choosing the value of $\rho$, we first choose $R_{0}$ to be small so that $R_{0}^{2\mu}\leq\rho^{n+2\beta}$. Using the value $\mu$ in \eqref{eq. mu choice in le4.5}, we see that Corollary~\ref{cor. corollary of 4.3} implies
    \begin{equation}\label{eq. a_k diff iteration}\begin{aligned}
        |a_{k+1}-a_{k}|\lesssim&\sqrt{\frac{\epsilon_{k}}{T_{k}}}+r_{k}^{2\mu}a_{k}+\rho^{2k\mu}\big(a_{0}+\sqrt{\frac{\epsilon_{0}}{T_{0}}}\big)+r_{k}^{2\mu}\cdot\frac{R^{2\mu}}{\rho^{\frac{n}{2}+\beta}}\cdot\max_{0\leq i\leq k}\big(a_{i}+\sqrt{\frac{\epsilon_{i}}{T_{i}}}\big)\\
        \leq&C_{1}\Big\{\sqrt{\frac{\epsilon_{k}}{T_{k}}}+\rho^{2k\mu}\max_{0\leq i\leq k}\big(a_{i}+\sqrt{\frac{\epsilon_{i}}{T_{i}}}\big)\Big\}\quad\mbox{as long as }R\leq R_{0}.
    \end{aligned}\end{equation}
    Besides, Corollary~\ref{cor. corollary of 4.4} implies that for all $R\leq R_{0}$,
    \begin{equation}\label{eq. sqrt iteration}\begin{aligned}
        \sqrt{\frac{\epsilon_{k+1}}{T_{k+1}}}\lesssim&\frac{R^{2\mu}}{\rho^{\frac{n}{2}+\beta}}\rho^{2k\mu}\cdot\big(a_{k}+\sqrt{\frac{\epsilon_{k}}{T_{k}}}\big)+\rho^{4\mu}\cdot\big(r_{k}^{2\mu}a_{k}+\sqrt{\frac{\epsilon_{k}}{T_{k}}}\big)\\
        &+\frac{\rho^{2k\mu}}{\rho^{\frac{n}{2}+\beta}}\cdot\big(a_{0}+\sqrt{\frac{\epsilon_{0}}{T_{0}}}\big)+\frac{R^{2\mu}}{\rho^{n+2\beta}}\cdot r_{k}^{2\mu}\cdot\max_{0\leq i\leq k}\big(a_{i}+\sqrt{\frac{\epsilon_{i}}{T_{i}}}\big)\\
        \leq&C_{1}\rho^{4\mu}\sqrt{\frac{\epsilon_{k}}{T_{k}}}+\frac{C_{1}}{\rho^{\frac{n}{2}+\beta}}\cdot\rho^{2k\mu}\max_{0\leq i\leq k}\big(a_{i}+\sqrt{\frac{\epsilon_{i}}{T_{i}}}\big).
    \end{aligned}\end{equation}
    Here, for simplicity, one can assume that $C_{1}\geq10$.

    Let us choose $\rho\leq\frac{1}{8}$ so small such that $C_{1}\rho^{\mu}\leq\frac{1}{8}$. Then, there exists a constant integer $K\geq10$ such that
    \begin{equation*}
        \frac{C_{1}}{\rho^{\frac{n}{2}+\beta}}\cdot\rho^{2k\mu}\leq\frac{\rho^{k\mu}}{8C_{1}},\quad\mbox{for all }k\geq K.
    \end{equation*}
    By setting $\displaystyle M_{k}:=\max_{0\leq i\leq k}\big(a_{i}+\sqrt{\frac{\epsilon_{i}}{T_{i}}}\big)$, we get from \eqref{eq. a_k diff iteration} and \eqref{eq. sqrt iteration} that
    \begin{equation}\label{eq. M_k and ep_k/T_k iteration}
        \left\{\begin{aligned}M_{k+1}\leq&M_{k}+2C_{1}\sqrt{\frac{\epsilon_{k}}{T_{k}}}+\frac{\rho^{k\mu}}{4C_{1}}\cdot M_{k},\\
        \sqrt{\frac{\epsilon_{k+1}}{T_{k+1}}}\leq&\frac{1}{8}\rho^{3\mu}\sqrt{\frac{\epsilon_{k}}{T_{k}}}+\frac{\rho^{k\mu}}{8C_{1}}\cdot M_{k},\end{aligned}\right.\quad\mbox{for all }k\geq K.
    \end{equation}
    For $k=0$, we recall that the initialization gives $a_{0}=0$, so $\epsilon_{0}=\|u\|_{L^{2}(\mathcal{C}_{R}^{+})}^{2}$. Applying Lemma \ref{lem. equivalence in upper cylinder purely harmonic} to $H$ and Lemma \ref{prop. equivalence in upper cylinder} to $u$ in $\mathcal{C}_{R}$ gives
    \begin{eqnarray*}
         R^{-\frac{n}{2}}\|H\|_{L^{2}(\mathcal{C}_{R}^{+})}\sim H(R\vec{e}_{n})=1,\quad R^{-\frac{n}{2}}\|u\|_{L^{2}(\mathcal{C}_{R}^{+})}\sim u(R\vec{e}_{n})=1.
    \end{eqnarray*}
    In particular, $\displaystyle\sqrt{\frac{\epsilon_{0}}{T_{0}}}\leq C(n,s,L)$. Then there exists $M=M(n,s,L,K,\beta)$ so that
    \begin{equation*}
        \max_{0\leq i\leq K}\big(a_{i}+\sqrt{\frac{\epsilon_{i}}{T_{i}}}\big)\leq M,\quad\mbox{i.e. }M_{0},\cdots,M_{K}\leq M.
    \end{equation*}
    Using the recursive inequality \eqref{eq. M_k and ep_k/T_k iteration}, one can inductively show that
    \begin{equation*}
        \sqrt{\frac{\epsilon_{k}}{T_{k}}}\leq\rho^{(k-K)\mu}\cdot M\mbox{ and }M_{k}\leq C_{1}M\cdot\big(4-3\rho^{(k-K)\mu}\big),\quad\mbox{for all }k\geq K.
    \end{equation*}
    This estimate, together with \eqref{eq. a_k diff iteration}, gives the desired estimate of Lemma~\ref{lem. convergence of a_k when R is small}.
\end{proof}

\section{Non-degeneracy}\label{sec. non-degeneracy}
\subsection{Outline of another Campanato iteration}
\begin{itemize}
    \item We let $\rho\in(0,1)$ be sufficiently small, and let $r_{k}=\rho^{k}R$.
    \item We use $b_{k}H(x)$ to approximate $u(x)$ from below in $\mathcal{C}_{r_{k}}$, where $b_{k}\in\mathbb{R}_{+}$. We let $b_{0}=1$, and other $b_{k}$'s are yet to be decided.
    \item Let $h_{k}'$ be the harmonic replacement of $\min\{u(x),b_{k}H(x)\}$ in $\mathcal{C}_{r_{k}/4}$, i.e.:
    \begin{equation}\label{eq. Dirichlet problem another}
        \left\{\begin{aligned}
            &\Delta h_{k}'=0&\mbox{in }&\mathcal{C}_{r_{k}/4}^{+},\\
            &h_{k}'=\min\{u,b_{k}H\}&\mbox{on }&\partial\mathcal{C}_{r_{k}/4}^{+}.
        \end{aligned}\right.
    \end{equation}
    \item For each $k\geq0$, let $b_{k+1}$ be defined as the following limit (existence of which is guaranteed by Theorem~\ref{thm. classical BHP} or \cite{K72}):
    \begin{equation*}
        b_{k+1}:=\lim_{x\to0}\frac{h_{k}'(x)}{H(x)}.
    \end{equation*}
    \item Let $\widetilde{h}_{k}$ and $\widetilde{H}_{k}$ be defined as follows:
    \begin{equation*}
        \widetilde{h}_{k}'(x)=h_{k}'(x)\cdot\chi_{\mathcal{C}_{r_{k}/4}^{+}}+\min\{u(x),b_{k}H(x)\}\cdot\chi_{\mathcal{C}_{r_{k}}^{+}\setminus\mathcal{C}_{r_{k}/4}^{+}},\quad\widetilde{H}_{k}'=b_{k}H\cdot\chi_{\mathcal{C}_{r_{k}}^{+}}.
    \end{equation*}
    \item Let us denote
    \begin{equation*}
        \delta_{k}=\big\|(u-b_{k}H)_{-}\big\|_{L^{2}(\mathcal{C}_{r_{k}})}^{2}\quad\mbox{and }T_{k}=\|H\|_{L^{2}(\mathcal{C}_{r_{k}})}^{2}.
    \end{equation*}
\end{itemize}
\subsection{On the second Dirichlet problem} In this subsection, we analyze the second Dirichlet problem \eqref{eq. Dirichlet problem another}.
\begin{lemma}\label{lemma5.1}
    There exists a constant $C=C(n,s,L)$, such that for all $k\geq0$,
    \begin{equation*}
        \big\|h_{k}'-b_{k}H\big\|_{L^{2}(\mathcal{C}_{r_{k}/4}^{+})}^{2}\leq C\cdot\Big(\delta_{k}+r_{k}^{4-4s}b_{k}^{2}T_{k}\Big).
    \end{equation*}
\end{lemma}
\begin{proof}
    \textbf{Step 1: Decomposition of the estimate.} Let
    \begin{equation}\label{eq. tilde H_k def in le6.1}
        \widetilde{H}_{k}'=b_{k}H\cdot\chi_{\mathcal{C}_{r_{k}}^{+}}\quad\mbox{and }v(x):=\widetilde{H}_{k}'-u.
    \end{equation}
    Let $v_{+}(x):=\max\{v(x),0\}$. Since
    \begin{equation*}
        \left\{\begin{aligned}
            &\Delta(b_{k}H-h_{k}')=0&\mbox{in }&\mathcal{C}_{r_{k}/4}^{+},\\
            &b_{k}H-h_{k}'=v_{+}&\mbox{on }&\partial\mathcal{C}_{r_{k}/4}^{+},
        \end{aligned}\right.
    \end{equation*}
    we must have $\big\|\nabla(b_{k}H-h_{k}')\big\|_{L^{2}(\mathcal{C}_{r_{k}/4}^{+})}\leq\big\|\nabla v_{+}\big\|_{L^{2}(\mathcal{C}_{r_{k}/4}^{+})}$. By Lemma \ref{lem. Hardy inequality 3.5}, we obtain that
    \begin{equation}\label{(h_k'-b_k*H)}
        \big\|h_{k}'-b_{k}H\big\|_{L^{2}(\mathcal{C}_{r_{k}/4}^{+})}^{2}\leq4r_{k}^{2}\|\nabla(b_{k}H-h_{k}')\|_{L^{2}(\mathcal{C}_{r_{k}/4}^{+})}^{2}\leq4r_{k}^{2}\|\nabla v_{+}\|_{L^{2}(\mathcal{C}_{r_{k}/4}^{+})}^{2}.
    \end{equation}
    Therefore, it suffices to estimate the energy of $v_{+}$. First, it is easy to see that
    \begin{equation}\label{eq. v=u-H_k' basic information}
        \|v_{+}\|_{L^{2}(\mathcal{C}_{r_{k}}^{+})}^{2}=\delta_{k}\quad\mbox{and }v\equiv-u\mbox{ in }\mathbb{R}^{n}\setminus\mathcal{C}_{r_{k}}.
    \end{equation}
    Let $\eta\geq0$ be the same cut-off function as in \eqref{eq. 4.1+6.1 eta}. Notice that $(-\Delta)^{s}v-\Delta v=(-\Delta)^{s}\widetilde{H}_{k}'$ in $\mathcal{C}_{r_{k}/2}^{+}$, then applying Lemma~\ref{lem. caccioppoli, a priori} implies
    \begin{equation}\label{eq. caccio for v+ le 6.1}\begin{aligned}
        \|\nabla v_{+}\|_{L^{2}(\mathcal{C}_{r_{k}/4}^{+})}^{2}\leq&C\cdot\Big\{r_{k}^{-2}\|v_{+}\|_{L^{2}(\mathcal{C}_{r_{k}/2}^{+})}^{2}+r_{k}^{n+2}\Big(\int_{x\notin\mathcal{C}_{r_{k}/2}}\frac{|v_{+}(x)|}{|x|^{n+2s}}dx\Big)^{2}\\
        &+r_{k}^{2-2s}\big[\eta\widetilde{H}_{k}'\big]_{H^{s}(\mathcal{C}_{r_{k}/2}^{+})}^{2}+r_{k}^{2-2s}\big[(1-\eta)\widetilde{H}_{k}'\big]_{H^{s}(\mathcal{C}_{r_{k}/2}^{+})}^{2}\Big\},
    \end{aligned}\end{equation}
    where we have decomposed the $H^{s}$ semi-norm of $\widetilde{H}_{k}'$ into the $H^{s}$ semi-norms of $\eta\widetilde{H}_{k}'$ and $(1-\eta)\widetilde{H}_{k}$, respectively. Therefore, using \eqref{eq. v=u-H_k' basic information}, combining with \eqref{(h_k'-b_k*H)}, one has
    \begin{align*}
        \big\|h_{k}'-b_{k}H\big\|_{L^{2}(\mathcal{C}_{r_{k}/4}^{+})}^{2}\leq&C\cdot\Big\{\delta_{k}+r_{k}^{n+4}\Big(\int_{x\notin\mathcal{C}_{r_{k}/2}}\frac{|v_{+}(x)|}{|x|^{n+2s}}dx\Big)^{2}\\
        &+r_{k}^{4-2s}\big[\eta\widetilde{H}_{k}'\big]_{H^{s}(\mathcal{C}_{r_{k}}^{+})}^{2}+r_{k}^{4-2s}\big[(1-\eta)\widetilde{H}_{k}'\big]_{H^{s}(\mathcal{C}_{r_{k}/2}^{+})}^{2}\Big\}.
    \end{align*}

    \textbf{Step 2: Estimate of the tail term.} Applying \eqref{eq. v=u-H_k' basic information} and the Cauchy-Schwarz inequality implies that
    \begin{equation}\label{eq. le 6.1 step 2}
        r_{k}^{n+4}\left(\int_{x\notin\mathcal{C}_{r_{k}/2}}\frac{|v_{+}|}{|x|^{n+2s}}dx\right)^{2}\leq Cr_{k}^{4-4s}\delta_{k}+Cr_{k}^{n+4}\left(\int_{x\notin\mathcal{C}_{r_{k}}}\frac{|u_{-}|}{|x|^{n+2s}}dx\right)^{2}\leq C\delta_{k},
    \end{equation}
    where we have used that fact that $u\geq0$ everywhere in the last step.

    \textbf{Step 3: Ending statement.} Later on, we just need to repeat the proof of Lemma~\ref{lem. hk-akH_L2}, and the details are omitted.
\end{proof}

\begin{lemma}\label{lemma5.2}
    There exists a constant $C=C(n,s,L)$, such that for all $k\geq0$,
    \begin{equation*}
        \big\|(\widetilde{h}_{k}'-u)_{+}\big\|_{L^{2}(\mathcal{C}_{r_{k}/4}^{+})}^{2}\leq C r_{k}^{4-4s}\cdot b_{k}^{2}T_{k},
    \end{equation*}
\end{lemma}
\begin{proof}
    \textbf{Step 1: Decomposition.} Let
    \begin{equation*}
        \widetilde{h}_{k}'(x)=h_{k}'(x)\cdot\chi_{\mathcal{C}_{r_{k}/4}^{+}}+\min\{u(x),b_{k}H(x)\}\cdot\chi_{\mathcal{C}_{r_{k}}^{+}\setminus\mathcal{C}_{r_{k}/4}^{+}}
    \end{equation*}
    and
    \begin{equation*}
        w=\min\{u(x),b_{k}H(x)\}\cdot\chi_{\mathcal{C}_{r_{k}}^{+}}+u\cdot\chi_{\mathbb{R}^{n}\setminus\mathcal{C}_{r_{k}}^{+}}.
    \end{equation*}
    Let
    \begin{equation*}
        v=\widetilde{h}_{k}'-w,\quad v_{+}=\max\{v,0\}.
    \end{equation*}
    Since the boundary value of $h_{k}'$ on $\partial\mathcal{C}_{r_{k}/4}^{+}$ is no more than $b_{k}H$, we must have $h_{k}'\leq b_{k}H$ in $\mathcal{C}_{r_{k}/4}^{+}$. Therefore, for all $x\in\mathcal{C}_{r_{k}/4}^{+}\cap\{v>0\}$, we must have $u(x)<\widetilde{h}_{k}'(x)\leq b_{k}H(x)$, so
    \begin{equation*}
        (-\Delta)^{s}w-\Delta w\geq0\quad\mbox{for }x\in\mathcal{C}_{r_{k}/4}^{+}\cap\{v>0\}.
    \end{equation*}
    It then follows from \eqref{eq. Dirichlet problem another} that $v$ satisfies
    \begin{equation*}
        \left\{\begin{aligned}
            &(-\Delta)^{s}v-\Delta v\leq(-\Delta)^{s}\widetilde{h}_{k}'&\mbox{in }&\mathcal{C}_{r_{k}/4}^{+}\cap\{v>0\},\\
            &v=0&\mbox{in }&\mathcal{C}_{r_{k}}\setminus\mathcal{C}_{r_{k}/4}^{+}\\
            &v=-u&\mbox{in }&\mathbb{R}^{n}\setminus\mathcal{C}_{r_{k}}.
        \end{aligned}\right.
    \end{equation*}
    By Lemma~\ref{lem. caccioppoli, 0 exterior condition} with $r=r_{k}/4$ and by Lemma~\ref{lem. Hardy inequality 3.5}, we have
    \begin{equation*}
        \|v_{+}\|_{L^{2}(\mathcal{C}_{r_{k}/4}^{+})}^{2}\leq4r_{k}^{2}\|\nabla v_{+}\|_{L^{2}(\mathcal{C}_{r_{k}/4}^{+})}^{2}\leq C r_{k}^{4-2s}\big[\widetilde{h}_{k}'\big]_{H^{s}(\mathcal{C}_{r_{k}/4}^{+})}^{2}+C r_{k}^{n+4}\Big(\int_{x\notin\mathcal{C}_{r_{k}}}\frac{v_{+}(x)}{|x|^{n+2s}}dx\Big)^{2}.
    \end{equation*}
    Since $u\geq0$ everywhere, we see that $v_{+}\equiv0$ outside $\mathcal{C}_{r_{k}}$, so
    \begin{equation*}
        \|v_{+}\|_{L^{2}(\mathcal{C}_{r_{k}/4}^{+})}^{2}\leq C r_{k}^{4-2s}\big[\widetilde{h}_{k}'\big]_{H^{s}(\mathcal{C}_{r_{k}/4}^{+})}^{2}.
    \end{equation*}
    Let $\eta\geq0$ be the same cut-off function as in \eqref{eq. eta in lem 4.2}. Then, we have
    \begin{equation*}
        \|v_{\pm}\|_{L^{2}(\mathcal{C}_{r_{k}/4}^{+})}^{2}\leq C r_{k}^{4-2s}\cdot\Big(\big[\eta\widetilde{h}_{k}'\big]_{H^{s}(\mathcal{C}_{r_{k}/4}^{+})}^{2}+\big[(1-\eta)\widetilde{h}_{k}'\big]_{H^{s}(\mathcal{C}_{r_{k}/4}^{+})}^{2}\Big).
    \end{equation*}
    
    \textbf{Step 2: Estimate of $\eta\widetilde{h}_{k}'$.} Since $\eta\widetilde{h}_{k}'$ is supported inside $\mathcal{C}_{r_{k}}$ and since $\eta\equiv1$ in $\mathcal{C}_{r_{k}/4}^{+}$, applying the Sobolev embedding $H^{1}\hookrightarrow H^{s}$ yields that
    \begin{align*}
        &\big[\eta\widetilde{h}_{k}'\big]_{H^{s}(\mathcal{C}_{r_{k}/4}^{+})}^{2}\leq C r_{k}^{2-2s}[\eta\widetilde{h}_{k}']_{H^{1}(\mathcal{C}_{r_{k}}^{+})}^{2}\\
        =&C r_{k}^{2-2s}\Big(\|\nabla h_{k}'\|_{L^{2}(\mathcal{C}_{r_{k}/4}^{+})}^{2}+\|\nabla(\eta\cdot\min\{u,b_{k}H\})\|_{L^{2}(\mathcal{C}_{r_{k}}^{+}\setminus\mathcal{C}_{r_{k}/4}^{+})}^{2}\Big).
    \end{align*}
    Since $h_{k}'$ is the harmonic replacement of $\eta\cdot\min\{u,b_{k}H\}$ inside $\mathcal{C}_{r_{k}/4}^{+}$, it follows that
    \begin{equation*}
        \|\nabla h_{k}'\|_{L^{2}(\mathcal{C}_{r_{k}/4}^{+})}\leq\|\nabla(\eta\cdot\min\{u,b_{k}H\})\|_{L^{2}(\mathcal{C}_{r_{k}/4}^{+})}.
    \end{equation*}
    Therefore, one has
    \begin{align*}
        &\big[\eta\widetilde{h}_{k}\big]_{H^{s}(\mathcal{C}_{r_{k}/4}^{+})}^{2}\leq Cr_{k}^{2-2s}\|\nabla(\eta\cdot\min\{u,b_{k}H\})\|_{L^{2}(\mathcal{C}_{r_{k}}^{+})}\\
        \leq&Cr_{k}^{2-2s}\Big(\|\nabla(b_{k}H-u)_{+}\|_{L^{2}(\mathcal{C}_{\frac{3}{4}r_{k}}^{+})}^{2}+b_{k}^{2}\|\nabla H\|_{L^{2}(\mathcal{C}_{\frac{3}{4}r_{k}}^{+})}^{2}+r_{k}^{-2}\|\min\{u,b_{k}H\}\|_{L^{2}(\mathcal{C}_{\frac{3}{4}r_{k}}^{+})}^{2}\Big)\\
        \leq&Cr_{k}^{2-2s}\Big(\|\nabla(b_{k}H-u)_{+}\|_{L^{2}(\mathcal{C}_{\frac{3}{4}r_{k}}^{+})}^{2}+r_{k}^{-2}b_{k}^{2}\|H\|_{L^{2}(\mathcal{C}_{r_{k}}^{+})}^{2}\Big).
    \end{align*}
    Let $\widetilde{H}_{k}'$ be the same as in \eqref{eq. tilde H_k def in le6.1}. Similar to \eqref{eq. caccio for v+ le 6.1} and \eqref{eq. le 6.1 step 2}, we have
    \begin{align*}
        \|\nabla(b_{k}H-u)_{+}\|_{L^{2}(\mathcal{C}_{\frac{3}{4}r_{k}}^{+})}^{2}\leq&C\Big\{r_{k}^{-2}\|(\widetilde{H}_{k}'-u)_{+}\|_{L^{2}(\mathcal{C}_{\frac{7}{8}r_{k}}^{+})}^{2}+r_{k}^{n+2}\Big(\int_{x\notin\mathcal{C}_{\frac{7}{8}r_{k}}}\frac{|(\widetilde{H}_{k}'-u)_{+}|}{|x|^{n+2s}}dx\Big)^{2}\\
        &+r_{k}^{2-2s}\big[\psi\widetilde{H}_{k}'\big]_{H^{s}(\mathcal{C}_{\frac{7}{8}r_{k}}^{+})}^{2}+r_{k}^{2-2s}\big[(1-\psi)\widetilde{H}_{k}'\big]_{H^{s}(\mathcal{C}_{\frac{7}{8}r_{k}}^{+})}^{2}\Big\}\\
        \leq&C\Big\{r_{k}^{-2}\cdot\delta_{k}+r_{k}^{2-2s}\big[\psi\widetilde{H}_{k}'\big]_{H^{s}(\mathcal{C}_{\frac{7}{8}r_{k}}^{+})}^{2}+r_{k}^{2-2s}\big[(1-\psi)\widetilde{H}_{k}'\big]_{H^{s}(\mathcal{C}_{\frac{7}{8}r_{k}}^{+})}^{2}\Big\},
    \end{align*}
    where the smooth cut-off function $\psi\geq0$ satisfies
    \begin{equation*}
        \psi\equiv1\mbox{ in }\mathcal{C}_{\frac{15}{16}r_{k}},\quad\psi\equiv0\mbox{ in }\mathbb{R}^{n}\setminus\mathcal{C}_{r_{k}},\quad|\nabla\psi|\leq\frac{C}{r_{k}}.
    \end{equation*}
    Similar to \textbf{Step 3-4} of the proof of Lemma~\ref{lem. hk-akH_L2}, we have
    \begin{equation*}
        \|\nabla(b_{k}H-u)_{+}\|_{L^{2}(\mathcal{C}_{\frac{3}{4}r_{k}}^{+})}^{2}\leq C\Big(r_{k}^{-2}\cdot\delta_{k}+r_{k}^{2-4s}b_{k}^{2}T_{k}\Big),
    \end{equation*}
    and hence
    \begin{equation*}
        \big[\eta\widetilde{h}_{k}'\big]_{H^{s}(\mathcal{C}_{r_{k}/4}^{+})}^{2}\leq Cr_{k}^{2-2s}\Big(r_{k}^{-2}\cdot\delta_{k}+r_{k}^{2-4s}b_{k}^{2}T_{k}+r_{k}^{-2}b_{k}^{2}T_{k}\Big)\leq Cr_{k}^{-2s}\cdot b_{k}^{2}T_{k}.
    \end{equation*}
    
    \textbf{Step 3: Estimate of $(1-\eta)\widetilde{h}_{k}'$.} One can quickly verify that
    \begin{equation*}
        (1-\eta)\widetilde{h}_{k}\equiv(1-\eta)\cdot\min\{u(x),b_{k}H(x)\}\cdot\chi_{\mathcal{C}_{r_{k}}\setminus\mathcal{C}_{r_{k}/2}}.
    \end{equation*}
    Then, one has
    \begin{equation*}
        \Big|\big(1-\eta(x)\big)\widetilde{h}_{k}'(x)-\big(1-\eta(y)\big)\widetilde{h}_{k}'(y)\Big|^{2}\leq b_{k}^{2}|H(y)|^{2}\cdot\chi_{\mathcal{C}_{r_{k}}\setminus\mathcal{C}_{r_{k}/2}}(y),\quad\mbox{for all }x\in\mathcal{C}_{r_{k}/4}^{+}.
    \end{equation*}
    Therefore,
    \begin{equation*}
        \big[(1-\eta)\widetilde{h}_{k}\big]_{H^{s}(\mathcal{C}_{r_{k}/4}^{+})}^{2}\leq\int_{x\in\mathcal{C}_{r_{k}/4}^{+},y\in\mathcal{C}_{r_{k}}\setminus\mathcal{C}_{r_{k}/2}}\frac{b_{k}^{2}|H(y)|^{2}}{|x-y|^{n+2s}}dydx.
    \end{equation*}
    Since $|x-y|\sim r_{k}$ for $(x,y)\in\mathcal{C}_{r_{k}/4}^{+}\times(\mathcal{C}_{r_{k}}\setminus\mathcal{C}_{r_{k}/2})$, we have
    \begin{equation*}
        \big[(1-\eta)\widetilde{h}_{k}\big]_{H^{s}(\mathcal{C}_{r_{k}/4}^{+})}^{2}\leq Cr_{k}^{-2s}\cdot b_{k}^{2}\|H\|_{L^{2}(\mathcal{C}_{r_{k}}^{+})}^{2}=Cr_{k}^{-2s}\cdot b_{k}^{2}T_{k}.
    \end{equation*}

    Summarizing all estimates above gives the desired estimate.
\end{proof}
\begin{lemma}\label{lem. cor of standard BHP-1}
    Let $\alpha$ be the exponent provided by Theorem~\ref{thm. classical BHP}. Then, there exists a constant $C=C(n,s,L,\alpha)$, such that for all $k\geq0$,
    \begin{equation*}
        0\leq b_{k}-b_{k+1}\leq C\Big\{\frac{\delta_{k}}{T_{k}}+r_{k}^{4-4s}b_{k}^{2}\Big\}^{\frac{1}{2}}\leq C\Big\{\sqrt{\frac{\delta_{k}}{T_{k}}}+r_{k}^{2-2s}b_{k}\Big\}.
    \end{equation*}
    Moreover,
    \begin{equation*}
        \Big\|\frac{h_{k}'}{H}-b_{k+1}\Big\|_{L^{\infty}(\mathcal{C}_{r_{k+1}}^{+})}^{2}\leq C\rho^{2\alpha}\cdot\Big\{\frac{\delta_{k}}{T_{k}}+r_{k}^{4-4s}b_{k}^{2}\Big\}.
    \end{equation*}
\end{lemma}
\begin{proof}
    Since $h_{k}'$ is the harmonic replacement of $\min\{u,b_{k}H\}$ in $\mathcal{C}_{r_{k}/{4}}^{+}$ and we have set $\displaystyle b_{k+1}:=\lim_{x\to0}\frac{h_{k}'(x)}{H(x)}$, we then have
    \begin{eqnarray*}
        b_{k+1}-b_{k}=\lim_{x\to0}\frac{h_{k}'(x)-b_{k}H(x)}{H(x)}.
    \end{eqnarray*}
    Moreover, it follows from the maximum principle that $0\leq b_{k+1}\leq b_{k}$.
     
    Similar to the proof of Lemma \ref{lem. cor of standard BHP}, since $h_{k}'-b_{k}H$ is harmonic in $\mathcal{C}_{r_{k}/{4}}^{+}$ and $h_{k}'-b_{k}H\equiv0$ in $\mathcal{C}_{r_{k}/4}^{-}$, applying Corollary~\ref{cor. L2 BHP} to $h_{k}'-b_{k}H$ gives
    \begin{equation*}
        b_{k}-b_{k+1}\leq C\cdot\frac{\big\|h_{k}'-b_{k}H\big\|_{L^{2}(\mathcal{C}_{r_{k}/4}^{+})}}{\|H\|_{L^{2}(\mathcal{C}_{r_{k}}^{+})}},\quad\Big\|\frac{h_{k}'}{H}-b_{k+1}\Big\|_{L^{\infty}(\mathcal{C}_{r_{k+1}}^{+})}^{2}\leq C\rho^{2\alpha}\cdot\frac{\|h_{k}'-b_{k}H\|_{L^{2}(\mathcal{C}_{r_{k}/4}^{+})}}{\|H\|_{L^{2}(\mathcal{C}_{r_{k}}^{+})}}.
    \end{equation*}
    Finally, applying Lemma \ref{lemma5.1} yields the desired estimate.
\end{proof}
\begin{lemma}\label{lem. error update-1}
    Let $\alpha$ be the exponent provided by Theorem~\ref{thm. classical BHP}. Then, there exists a constant $C=C(n,s,L,\alpha)$, such that for all $k\geq0$, one has
    \begin{align*}
        \frac{\delta_{k+1}}{T_{k+1}}\leq C\rho^{2\alpha} \frac{\delta_{k}}{T_{k}}+C\cdot\rho^{-(n+2\beta)}r_{k}^{4-4s}b_k^2.
    \end{align*}
\end{lemma}
\begin{proof}
By the decomposition $b_{k+1}H-u=(b_{k+1}H-h_k')+(h_k'-u)$ in $C_{r_{k+1}}^+$, we have
\begin{align*}
    \delta_{k+1}\leq&2\|h_k'-b_{k+1}H\|_{L^2(C_{r_{k+1}}^+)}^2+2\|(h_k'-u)_+\|_{L^2(C_{r_{k+1}}^+)}^2\\
    \leq&2\|\frac{h_k'}{H}-b_{k+1}\|_{L^\infty(C_{r_{k+1}}^+)}^2T_{k+1}+2\|(h_k'-u)_+\|_{L^2(C_{r_{k+1}}^+)}^2.
\end{align*}
Substituting the estimates in Lemma \ref{lemma5.2} and Lemma \ref{lem. cor of standard BHP-1} to above inequality gives
\begin{eqnarray*}
  \frac{\delta_{k+1}}{T_{k+1}}&\leq& 2\|\frac{h_k'}{H}-b_{k+1}\|_{L^\infty(C_{r_{k+1}}^+)}^2+2\frac{\|(h_k'-u)_+\|_{L^2(C_{r_{k+1}}^+)}^2}{T_{k+1}}\\
 &\leq&C\rho^{2\alpha}\cdot\Big\{\frac{\delta_{k}}{T_{k}}+r_{k}^{4-4s}b_{k}^{2}\Big\}+C r_{k}^{4-4s}\cdot b_{k}^{2}\frac{T_{k}}{T_{k+1}}\\
 &\leq&C\rho^{2\alpha} \frac{\delta_{k}}{T_{k}}+
 C(\rho^{2\alpha}+\rho^{-(n+2\beta)})r_k^{4-4s}b_k^2,
\end{eqnarray*}
where we have used the estimate \eqref{eq. T_(k+1) vs T_k} again in the last step.
\end{proof}

\subsection{Positivity of \texorpdfstring{$b_{\infty}$}{Lg}} In the following, we will prove that the limit of $b_{k}$ is positive. Recall that $a_{k}\geq b_{k}$, we then see that the limit of $a_{k}$ is also uniformly strictly positive.
\begin{lemma}\label{lem. b_k bounded from below}
    There exists a radius $R_{0}=R_{0}(n,s,L,K,\beta)$, such that as long as $r_{0}=R\leq R_{0}$, then $b_{k}$ is convergent and $\lim\limits_{k\rightarrow\infty}b_{k}\geq c_{1}(n,s,L,K,\beta)>0$.
\end{lemma}
\begin{proof}
    We first provide a lower bound for $b_{1}$ (independent of $R\leq1$). In fact, since $u(R\vec{e}_{n})=H(R\vec{e}_{n})=1$, applying the interior Harnack principle for harmonic functions and mixed-order harmonic functions (Lemma~\ref{lem. GK22 8.3 mixed order interior Harnack}) yields that
    \begin{equation*}
        u(x)\sim H(x)\sim1,\quad\mbox{for }x\in\big\{(x',x_{n}):|x'|\leq\frac{R}{4},x_{n}=g(x')+\frac{R}{4}\big\}\subseteq\partial\mathcal{C}_{R/4}^{+}.
    \end{equation*}
    Let $\epsilon\leq\frac{1}{10\sqrt{L^{2}+1}}$ be fixed. Using a fundamental solution (as a barrier function) defined in
    \begin{equation*}
        \mathcal{C}_{R/4}^{+}\cap\Big(B_{\frac{R}{8\sqrt{L^{2}+1}}}(\vec{p})\setminus B_{\epsilon R/4}(\vec{p})\Big)\quad\mbox{where }\vec{p}=(1+\sqrt{L^{2}+1}\cdot\epsilon)\cdot\frac{R}{4}\vec{e}_{n}\mbox{ and }\epsilon\ll1,
    \end{equation*}
    we see that $h_{0}'\big((\frac{1}{4}-\epsilon)R\big)\gtrsim1$. Then, it follows from Theorem~\ref{thm. classical BHP} that
    \begin{equation}\label{eq. b_1 def and lower bound}
        b_{1}=\lim_{x\to0}\frac{h_{1}'(x)}{H(x)}\geq c_{1}(n,s,L).
    \end{equation}
    
    Next, by Lemma~\ref{lem. cor of standard BHP-1} and Lemma~\ref{lem. error update-1}, there exists a constant $C_{2}>0$ such that
    \begin{equation*}
        0\leq b_{k}-b_{k+1}\leq C_{2}\cdot\Big(\sqrt{\frac{\delta_{k}}{T_{k}}}+r_{k}^{2-2s}b_{k}\Big),\quad\sqrt{\frac{\delta_{k+1}}{T_{k+1}}}\leq C_{2}\cdot\Big(\rho^{\alpha} \sqrt{\frac{\delta_{k}}{T_{k}}}+\rho^{-\frac{n}{2}-\beta}r_{k}^{2-2s}b_{k}\Big).
    \end{equation*}
    Let $\mu=\min\{\alpha/3,1-s\}$, and let $\rho$ be sufficiently small, such that $C_{2}\rho^{\mu}\leq1$. Next, let $R_{0}$ be sufficiently small, such that
    \begin{equation*}
        C_{2}\rho^{-\frac{n}{2}-\beta}R^{2-2s}\leq\rho^{2\mu}\quad\mbox{for all }R\leq R_{0}.
    \end{equation*}
    Consequently, we get that
    \begin{equation}\label{eq. simplified recursion of b_k}
        0\leq b_{k}-b_{k+1}\leq\rho^{-\mu}\sqrt{\frac{\delta_{k}}{T_{k}}}+\rho^{2\mu(1+k)}b_{k},\quad\sqrt{\frac{\delta_{k+1}}{T_{k+1}}}\leq\rho^{2\mu}\sqrt{\frac{\delta_{k}}{T_{k}}}+\rho^{2\mu(1+k)}b_{k}.
    \end{equation}

    Recall that one always has $b_{k}\leq b_{0}=1$ and also $\delta_{k}\leq T_{k}$. Then, given that $\rho$ is sufficiently small, applying the second inequality of \eqref{eq. simplified recursion of b_k} recursively gives that
    \begin{equation*}
        \sqrt{\frac{\delta_{k}}{T_{k}}}\leq\rho^{\frac{3}{2}k\mu},\quad\mbox{for all }k\geq1.
    \end{equation*}
    Combining this with the first inequality of \eqref{eq. simplified recursion of b_k} gives that
    \begin{equation*}
        b_{k+1}\geq(1-\rho^{2\mu(1+k)})\cdot b_{k}-\rho^{(\frac{3}{2}k-1)\mu}\geq(1-\rho^{2k\mu})\cdot b_{k}-\rho^{k\mu/2},\quad\mbox{for all }k\geq1.
    \end{equation*}
    Using the fact \eqref{eq. b_1 def and lower bound}, we see that
    \begin{equation*}
        b_{k}\geq\frac{1}{2}c_{1},\quad\mbox{given that }\rho\ll1.
    \end{equation*}
    By slightly decrementing $c_{1}$, we have finishes the proof of Lemma~\ref{lem. b_k bounded from below}.
\end{proof}
\section{Proof of main results}\label{sec. Proof of main results}
In this section, we prove the main results. As a start, by combining the estimates in Section~\ref{sec. Schauder estimate} and Section~\ref{sec. non-degeneracy}, we provide the proof of Theorem~\ref{thm. pointwise Schauder}.
\begin{proof}[Proof of Theorem~\ref{thm. pointwise Schauder}]
    Let $R_{0}$ be the minimal value of the constants $R_{0}$'s in Lemma~\ref{lem. convergence of a_k when R is small} and in Lemma~\ref{lem. b_k bounded from below}. The proof is divided into two cases. We first prove Theorem~\ref{thm. pointwise Schauder} when $R$ is small, and then consider the case that $R\sim1$.

    \textbf{Case 1: $R\leq R_{0}$.} In this case, by noticing that $a_{k}\geq b_{k}$, it then follows from Lemma~\ref{lem. convergence of a_k when R is small} and in Lemma~\ref{lem. b_k bounded from below} that $a_{k}\to a_{\infty}$ with $C^{-1}\leq a_{\infty}\leq C$ and $|a_{k}-a_{\infty}|\leq C\cdot\rho^{k\mu}$. Therefore, we have that
    \begin{equation*}
        \|u-a_{\infty}H\|_{L^{2}(\mathcal{C}_{r_{k}}^{+})}^{2}\lesssim|a_{k}-a_{\infty}|^{2}\cdot T_{k}+\delta_{k}\lesssim\rho^{2k\mu}\cdot T_{k}.
    \end{equation*}
    This verifies Theorem~\ref{thm. pointwise Schauder} when $R\leq R_{0}$.

    \textbf{Case 2: $R_{0}\leq R\leq1$.} Since the constant $R_{0}(n,s,L,\beta)$ is uniform, applying the interior Harnack principle to $H$ and to $u$ (recall Lemma~\ref{lem. GK22 8.3 mixed order interior Harnack}) implies that
    \begin{equation*}
        H(R_{0}\vec{e}_{n})\sim H(R\vec{e}_{n})=1,\quad u(R_{0}\vec{e}_{n})\sim u(R\vec{e}_{n})=1.
    \end{equation*}
    Then, the proof of Theorem~\ref{thm. pointwise Schauder} in \textbf{Case 2} follows from \textbf{Case 1} in $\mathcal{C}_{2R_{0}}$.
\end{proof}

In the remaining part of this section, we prove Theorem~\ref{thm. main result}.
\subsection{Interior regularity improvement}
We use the same notations as Section \ref{sec. Schauder estimate}. Let $a_{\infty}$ be the limit of $a_{k}$. Since $g(0)=0$ and $|g(x')|\le L|x'|$, we can choose
\begin{equation*}
 \theta=\frac{1}{16\sqrt{L^{2}+1}},\quad\mbox{so that }B_{2\theta r}(\frac{r}{2}\vec{e}_{n})\subset\mathcal{C}_{r}^{+}.
\end{equation*}
The following estimate concerns the interior higher regularity of the ratio $u/H$:
\begin{lemma}\label{lem. u/H-ainfty}
For any $0<r\leq R$, we have
\begin{equation}\label{u/H-ainfty}
    \left\|\frac{u}{H}-a_\infty\right \|_{L^\infty\left(B_{\theta r/2}(\frac{r}{2}\vec{e}_{n})\right)}\leq C\left(\frac{r}{R}\right)^{\mu},\quad\left[\frac{u}{H}-a_\infty\right ]_{C^\mu\left(B_{\theta r/4}(\frac{r}{2}\vec{e}_{n})\right)}\leq \frac{C}{R^{\mu}}.
\end{equation}
\end{lemma}
\begin{proof}
In fact, for any $0<r\leq R$, there exists $k\in\mathbb{N}$ such that
\begin{equation*}
    r_{k+1}=\rho^{k+1}R<r\leq \rho^{k}R=r_{k}.
\end{equation*}
By Lemma~\ref{lem. equivalence in upper cylinder purely harmonic} and the interior Harnack principle, one has
\begin{equation}\label{eq. denominator regularity}
    \inf_{B_{\theta r/2}(\frac{r}{2}\vec{e}_{n})}H\sim\sup_{B_{\theta r/2}(\frac{r}{2}\vec{e}_{n})}H\sim H(r\vec{e}_{n}),\quad\mbox{and }[H]_{C^{\mu}\left(B_{\theta r/2}(\frac{r}{2}\vec{e}_{n})\right)}\lesssim r^{-\mu}\cdot H(r\vec{e}_{n}).
\end{equation}
Set $w=a_{k}H\chi_{\mathcal{C}_{r^{+}}}-u$.
Then, it suffices to prove that
\begin{equation}\label{u/H-ak}
    \|w\|_{L^\infty\left(B_{\theta r/2}(\frac{r}{2}\vec{e}_{n})\right)}+r^{\mu}[w]_{C^\mu\left(B_{\theta r/4}(\frac{r}{2}\vec{e}_{n})\right)}\lesssim\left(\frac{r}{R}\right)^{\mu}\cdot H(r\vec{e}_{n}).
\end{equation}
Once \eqref{u/H-ak} is verified, then the desired estimates in Lemma~\ref{lem. u/H-ainfty} follow from \eqref{eq. denominator regularity} and the fact $|a_{\infty}-a_{k}|\leq C\rho^{k\mu}$ (recall Lemma~\ref{lem. convergence of a_k when R is small}).

\textbf{Step~1: De Giorgi estimate of $w$.} Clearly, we see that $w$ satisfies
\begin{eqnarray*}
    (-\Delta)^{s}w-\Delta w=(-\Delta)^{s}(a_{k}H\chi_{\mathcal{C}_{r}^{+}})\quad \text{in}~B_{\theta r}(\frac{r}{2}\vec{e}_{n}).
\end{eqnarray*}
Applying Lemma \ref{lem. GK22 4.2 mixed order De Giorgi} to $w$ in $B_{\theta r}(\frac{r}{2}\vec{e}_{n})$ gives that
\begin{equation}\label{vinftythetar}
\begin{aligned}
 \|w\|_{L^\infty(B_{\theta r/2}(\frac{r}{2}\vec{e}_{n}))}
 \leq& C\left(r^{-n/2}\|w\|_{L^2(B_{\theta r}(\frac{r}{2}\vec{e}_{n}))}
 +r^2\int_{\mathbb{R}^{n}\setminus B_{\theta r}(\frac{r}{2}\vec{e}_{n})}
 \frac{|w(y)|}{|\frac{r}{2}\vec{e}_{n}-y|^{n+2s}}dy\right.\\
 &+r^2\|(-\Delta)^{s}(a_{k}H\chi_{\mathcal{C}_{r}^{+}})\|_{L^\infty(B_{\theta r}(\frac{r}{2}\vec{e}_{n}))}\bigg).
\end{aligned}
\end{equation}
Now we estimate the last two terms in the above inequality.

\textbf{Step~2: Estimate of $r^2\displaystyle \int_{\mathbb{R}^{n}\setminus B_{\theta r}(\frac{r}{2}\vec{e}_{n})}\frac{|w(y)|}{|\frac{r}{2}\vec{e}_{n}-y|^{n+2s}}dy$.} We decompose the tail term into integrals in the following two regions:
\begin{eqnarray*}
    \mathbb{R}^{n}\setminus B_{\theta r}(\frac{r}{2}\vec{e}_{n})=(\mathcal{C}_{r}\setminus B_{\theta r}(\frac{r}{2}\vec{e}_{n}))\cup(\mathbb{R}^{n}\setminus \mathcal{C}_{r}).
\end{eqnarray*}
In $\mathcal{C}_{r}\setminus B_{\theta r}(\frac{r}{2}\vec{e}_{n})$, one has $\left|\displaystyle\frac{r}{2}\vec{e}_{n}-y\right|\gtrsim r$. By the Cauchy-Schwarz inequality, we have
\begin{eqnarray*}
    \int_{\mathcal{C}_{r}\setminus B_{\theta r}(\frac{r}{2}\vec{e}_{n})}\frac{|w(y)|}{|\frac{r}{2}\vec{e}_{n}-y|^{n+2s}}dy \leq Cr^{-\frac{n}{2}-2s}\|w\|_{L^{2}(\mathcal{C}_{r}^{+})}.
\end{eqnarray*}
In $\mathbb{R}^{n}\setminus\mathcal{C}_{r}$, one has $\left|\displaystyle\frac{r}{2}\vec{e}_{n}-y\right|\sim|y|$ and $w=-u$, so it follows that
\begin{eqnarray*}
    \int_{\mathbb{R}^{n}\setminus\mathcal{C}_{r}}\frac{|w(y)|}{|\frac{r}{2}\vec{e}_{n}-y|^{n+2s}}dy\sim\int_{\mathbb{R}^{n}\setminus\mathcal{C}_{r}}\frac{|u(y)|}{|y|^{n+2s}}dy.
\end{eqnarray*}
By \eqref{eq. tail term in cor 5.1}, \eqref{eq. T_(k+1) vs T_k}, and \eqref{eq. mu choice in le4.5}, we have that
\begin{eqnarray*}
    r^{\frac{n}{2}+2}\int_{\mathbb{R}^{n}\setminus \mathcal{C}_{r}}\frac{|u(y)|}{|y|^{n+2s}}dy\leq C\rho^{k\mu}\sqrt{T_{k}}.   
\end{eqnarray*}
Therefore,
\begin{eqnarray*}
  r^{2}\int_{\mathbb{R}^{n}\setminus B_{\theta r}(\frac{r}{2}\vec{e}_{n})}
 \displaystyle\frac{|w(y)|}{|\frac{r}{2}\vec{e}_{n}-y|^{n+2s}}dy\leq Cr^{-\frac{n}{2}}\left(\|w\|_{L^{2}(\mathcal{C}_{r}^{+})}+\rho^{k\mu}\sqrt{T_{k}}\right).
\end{eqnarray*}

\textbf{Step~3: Estimate of $r^{2}\|(-\Delta)^{s}(a_{k}H\chi_{\mathcal{C}_{r}^{+}})\|_{L^\infty(B_{\theta r}(\frac{r}{2}\vec{e}_{n}))}$.} Since $H$ is harmonic in $\mathcal{C}_{2R}^{+}$, it then froms Lemma \ref{lem. equivalence in upper cylinder purely harmonic} and the property of harmonic functions that
\begin{equation}\label{leqthetar}
  \|H\chi_{\mathcal{C}_{r}^{+}}\|_{L^{\infty}(\mathbb{R}^{n})}=\|H\|_{L^{\infty}(\mathcal{C}_{r}^{+})}\leq CH(r\vec{e}_{n}).
\end{equation}
For any $x\in B_{\theta r}(\frac{r}{2}\vec{e}_{n})$, one has that $H\chi_{\mathcal{C}_{r}^{+}}$ is harmonic in $B_{\theta r}(x)$ and hence the mean value property applies. Consequently,
\begin{equation*}
    (-\Delta)^{s}(a_{k}H\chi_{\mathcal{C}_{r}^{+}})(x)=a_{k}C_{n,s}\int_{y\notin B_{\theta r}(x)}\frac{H(x)-H(y)\chi_{\mathcal{C}_{r}^{+}}(y)}{|x-y|^{n+2s}}dy.
\end{equation*}
If $|y|\geq \theta r$, then by \eqref{leqthetar},
\begin{eqnarray*}
    |H(x)-H(y)\chi_{\mathcal{C}_{r}^{+}}(y)|\leq2\|H\|_{L^{\infty}(\mathcal{C}_{r}^{+})}\leq CH(r\vec{e}_{n}).
\end{eqnarray*}
Therefore, we have
\begin{eqnarray*}
    r^2\|(-\Delta)^{s}(a_{k}H\chi_{\mathcal{C}_{r}^{+}})\|_{L^\infty(B_{\theta r}(\frac{r}{2}\vec{e}_{n}))}\lesssim a_{k}r^{2}\left(\int_{y\notin B_{\theta r}(x)}\frac{H(r\vec{e}_{n})}{|x-y|^{n+2s}}dy\right)\lesssim a_{k}r^{2-2s}H(r\vec{e}_{n}).
\end{eqnarray*}

\textbf{Step 4: $L^{\infty}$ estimate of $w$.} Substituting \textbf{Step 2-3} into \eqref{vinftythetar} gives that
\begin{align*}
    \|w\|_{L^\infty(B_{\theta r/2}(\frac{r}{2}\vec{e}_{n}))}\lesssim&r^{-\frac{n}{2}}\|w\|_{L^{2}(\mathcal{C}_{r}^{+})}+r^{-\frac{n}{2}}\rho^{k\mu}\sqrt{T_{k}}+a_{k}r^{2-2s}H(r\vec{e}_{n})\\
    =&r^{-\frac{n}{2}}\sqrt{\epsilon_{k}}+r^{-\frac{n}{2}}\rho^{k\mu}\sqrt{T_{k}}+a_{k}r^{2-2s}H(r\vec{e}_{n}).
\end{align*}
By Lemma~\ref{lem. convergence of a_k when R is small} and also Lemma~\ref{lem. equivalence in upper cylinder purely harmonic}, we see that for $r_{k+1}\leq r\leq r_{k}$ with $k$ sufficiently small (depending on $R_{0}$ in Lemma~\ref{lem. convergence of a_k when R is small}), it holds that
\begin{equation*}
    \|w\|_{L^\infty(B_{\theta r/2}(\frac{r}{2}\vec{e}_{n}))}\lesssim\rho^{k\mu}H(r\vec{e}_{n})\sim\big(\frac{r}{R}\big)^{\mu}H(r\vec{e}_{n}).
\end{equation*}

\textbf{Step 5: $C^{\mu}$ estimate of $w$.} Applying Lemma \ref{lem. interiorholder} to $w$ in $B_{\theta r/2}(\frac{r}{2}\vec{e}_{n})$ and using the estimates in the previous steps implies that
\begin{equation*}
    [w]_{C^{\mu}(B_{\theta r/4}(\frac{r}{2}\vec{e}_{n}))}\lesssim R^{-\mu}H(r\vec{e}_{n}).
\end{equation*}
Then, we have verified \eqref{u/H-ak}, and thus have finished the proof of Lemma~\ref{lem. u/H-ainfty}.
\end{proof}

\subsection{Covering argument} We have already shown that the harmonic function $H$ grows sub-quadratically near the boundary (see Lemma~\ref{lem. small slope implies growth rate <2}). Then, by applying Theorem~\ref{thm. pointwise Schauder} and Lemma~\ref{lem. u/H-ainfty}, together with a covering argument, we are able to prove Theorem~\ref{thm. main result}. Now we give the proof of Theorem \ref{thm. main result}.
\begin{proof}[Proof of Theorem \ref{thm. main result}]
\textbf{Step~1: Translation of the origin.} We first translate other boundary points to the origin and apply Lemma~\ref{lem. u/H-ainfty}. For any $P=(p',g(p'))\in\Gamma$ with $p'\in B_{\frac{3}{2}R}'$, applying Lemma \ref{lem. small slope implies growth rate <2} implies that the translated harmonic function $H(P+\cdot)$ has the same sub-quadratic growth constants $(K,\beta)$. Then, Lemma~\ref{lem. u/H-ainfty} (together with the interior Harnack principles for $u$ and $H$) implies that there exists a leading coefficient $C^{-1}\leq a_{\infty}(P)\leq C$, such that for all $r\leq\frac{R}{10}$,
\begin{equation}\label{eq. u/H-a(P)}
    \left\|\frac{u}{H}-a_{\infty}(P)\right\|_{L^\infty\left(B_{\theta r/2}(P+\frac{r}{2}\vec{e}_{n})\right)}+r^{\mu}\left[\frac{u}{H}-a_\infty(P)\right]_{C^\mu\left(B_{\theta r/4}(P+\frac{r}{2}\vec{e}_{n})\right)}\leq C\left(\frac{r}{R}\right)^{\mu}.
\end{equation}

\textbf{Step~2: $C^{\mu}$-continuity of $a_{\infty}(P)$ along the boundary.} For any $P_{1},P_{2}\in\Gamma$ sufficiently close to each other with $p_{i}'\in B_{\frac{3}{2}R}'$. Then, there exists $r_{1}$ and $r_{2}$ such that
\begin{equation*}
    r_{i}\leq\min\big\{C|P_{1}-P_{2}|,\frac{R}{10}\big\},\quad\mbox{and }B_{\theta r_{1}/2}(P_{1}+\frac{r_{1}}{2}\vec{e}_{n})\cap B_{\theta r_{2}/2}(P_{2}+\frac{r_{2}}{2}\vec{e}_{n})\neq\emptyset.
\end{equation*}
Let $X\in B_{\theta r_{1}/2}(P_{1}+\frac{r_{1}}{2}\vec{e}_{n})\cap B_{\theta r_{2}/2}(P_{2}+\frac{r_{2}}{2}\vec{e}_{n})$ be a common point of the two balls, then \eqref{eq. u/H-a(P)} implies
\begin{align*}
    |a_{\infty}(P_{1})-a_{\infty}(P_{2})|\leq&\left|\frac{u(X)}{H(X)}-a_{\infty}(P_{1})\right|+\left|\frac{u(X)}{H(X)}-a_{\infty}(P_{2})\right|\\
    \leq&C\left(\frac{r_{1}}{R}\right)^{\mu}+C\left(\frac{r_{2}}{R}\right)^{\mu}\leq C\left(\frac{|P_{1}-P_{2}|}{R}\right)^{\mu}.
\end{align*}
In other words, we obtain the following $C^{\mu}$-continuity of $a_{\infty}(P)$ along the boundary:
\begin{equation}\label{ainftyholder}
    \|a_{\infty}(\cdot)\|_{L^{\infty}(\Gamma\cap\{|x'|\leq\frac{3}{2}R\})}+R^{\mu}[a_{\infty}(\cdot)]_{C^{\mu}(\Gamma\cap\{|x'|\leq\frac{3}{2}R\})}\leq C.
\end{equation}

\textbf{Step~3: $C^{\mu}$ estimate of $\displaystyle\frac{u}{H}$.} For any $x=(x',x_{n}),~y=(y',y_{n})$ in
$$\mathcal{C}_{R}^{+}\cap\{(x',x_{n})|\ |x'|<R,\ g(x')<x_{n}<g(x')+\frac{R}{20}\}\triangleq \mathcal{C}_{R,R/20}^{+},$$
we denote
\begin{equation*}
    P_{x}=(x',g(x')),\quad P_{y}=(y',g(y')),\quad d_{x}=|x_{n}-g(x')|,\quad d_{y}=|y_{n}-g(y')|.
\end{equation*}
Without loss of generality, we assume $d_{x}\leq d_{y}$. Consider the following two cases:
\begin{itemize}
    \item \textbf{Case 1: $\displaystyle\frac{\theta}{4}d_{x}\leq|x-y|$.} In this case,
    \begin{equation*}
        |P_{x}-P_{y}|\leq\sqrt{L^{2}+1}\cdot|x-y|\mbox{ and }|d_{x}-d_{y}|\leq(L+1)\cdot|x-y|.
    \end{equation*}
    Applying \textbf{Step 2} then gives
    \begin{align*}
        \left|\frac{u}{H}(x)-\frac{u}{H}(y)\right|\leq&\left|\frac{u}{H}(x)-a_{\infty}(P_{x})\right|+ \left|a_{\infty}(P_{x})-a_{\infty}(P_{y})\right|+ \left|\frac{u}{H}(y)-a_{\infty}(P_{y})\right|\\
        \lesssim&\left(\frac{d_{x}}{R}\right)^{\mu}+\left(\frac{|P_{x}-P_{y}|}{R}\right)^{\mu}+\left(\frac{d_{y}}{R}\right)^{\mu}\lesssim\left(\frac{|x-y|}{R}\right)^{\mu}.
    \end{align*}
    \item \textbf{Case 2: $\displaystyle\frac{\theta}{4}d_{x}\geq|x-y|$.} In this case, one has $y\in B_{\theta d_{x}/2}(x)$. Applying \eqref{eq. u/H-a(P)} with $P=P_{x}$ and $r=2d_{x}$ then gives
    \begin{equation*}
        \left|\frac{u}{H}(x)-\frac{u}{H}(y)\right|\lesssim\left[\frac{u}{H}-a_\infty(P)\right]_{C^\mu\left(B_{\theta d_{x}/2}(x)\right)}\cdot|x-y|^{\mu}\lesssim\left(\frac{|x-y|}{R}\right)^{\mu}.
    \end{equation*}
\end{itemize}
Combining these two cases completes the proof of $C^{\mu}$-regularity for $\displaystyle\frac{u}{H}$ in $\mathcal{C}_{R,R/20}^{+}$. Since $C^{-1}\leq a_{\infty}(P)\leq C$ for $P\in\Gamma$ with $p'\in B_{\frac{3}{2}R}'$, we see that $\displaystyle\frac{u}{H}$ is uniformly bounded from above and below in $\mathcal{C}_{R,R/20}^{+}$, hence the proof of Theorem~\ref{thm. main result} is finished combining with proper interior H\"{o}lder estimates for $\displaystyle\frac{u}{H}$ in $\mathcal{C}_{R}^{+}\setminus \mathcal{C}_{R,R/20}^{+}$.
\end{proof}
\section{Example for the failure of BHP in a critical cone}\label{sec. counterexample for the critical slope}
In this section, we show Theorem~\ref{thm. counterexample} via contradiction. To simplify the proof, suppose that \eqref{eq. main estimate} holds, with
\begin{equation}\label{eq. impossible condition}
    M^{-1}\leq\frac{u}{H}\leq M\mbox{ in }\mathcal{C}_{1}^{+},\quad\lim_{x\to0}\frac{u(x)}{H(x)}=1.
\end{equation}
We would like to derive a contradiction, given that \eqref{eq. mixed harmonic} holds. The key is the following estimate of $\Delta u$ near the vertical ray $r\vec{e}_{n}$:
\begin{lemma}\label{lem. what happens ironically?}
    Let $R=1$ and $g(x')=\frac{1}{\sqrt{n-1}}\cdot|x'|$. Let $H=(n-1)\cdot x_{n}^{2}-|x'|^{2}$ and assume that $u$ satisfies \eqref{eq. mixed harmonic}. Suppose that \eqref{eq. impossible condition} holds, then for sufficiently small $r$, we have
    \begin{equation*}
        \Delta u(x)=(-\Delta)^{s}u(x)\leq-c,\quad\mbox{for }x\in\mathcal{C}_{r}^{+}\cap\{x_{n}\geq10|x'|\}.
    \end{equation*}
\end{lemma}
\begin{proof}
    Let $\rho=\frac{|x|}{10}$. Clearly, $B_{2\rho}(x)\subseteq\mathcal{C}_{20\rho}^{+}\subseteq\mathcal{C}_{2r}^{+}\subseteq\mathcal{C}_{1}^{+}$. Then:
    \begin{align*}
        (-\Delta)^{s}u(x)=&C_{n,s}\int_{B_{\rho}(x)}\frac{u(x)-u(y)}{|x-y|^{n+2s}}dy+C_{n,s}\int_{\mathcal{C}_{20\rho}\setminus B_{\rho}(x)}\frac{u(x)-u(y)}{|x-y|^{n+2s}}dy\\
        &+C_{n,s}\int_{\mathcal{C}_{1}\setminus\mathcal{C}_{20\rho}}\frac{u(x)-u(y)}{|x-y|^{n+2s}}dy+C_{n,s}\int_{\mathbb{R}^{n}\setminus\mathcal{C}_{1}}\frac{u(x)-u(y)}{|x-y|^{n+2s}}dy\\
        =:&I_{1}+I_{2}+I_{3}+I_{4}.
    \end{align*}

    \textbf{Estimate of $I_{1}$.} By the assumption \eqref{eq. impossible condition}, we have
    \begin{equation*}
        \|u\|_{L^{\infty}(B_{2\rho}(x))}\leq M\cdot\|H\|_{L^{\infty}(B_{2\rho}(x))}\lesssim M\cdot\rho^{2}.
    \end{equation*}
    By Lemma~\ref{lem. tail estimate}, we have that
    \begin{equation*}
        \int_{y\notin B_{2\rho}(x)}\frac{|u(y)|}{|x-y|^{n+2s}}dy\lesssim\frac{u(x)}{\rho^{2}}\lesssim M.
    \end{equation*}
    Therefore, applying \cite[Theorem 1.1]{WWZ26} yields
    \begin{equation*}
        \|D^{2}u\|_{L^{\infty}(B_{\rho}(x))}\lesssim\rho^{-2}\|u\|_{L^{\infty}(B_{2\rho}(x))}+\int_{y\notin B_{2\rho}(x)}\frac{|u(y)|}{|x-y|^{n+2s}}dy\lesssim M.
    \end{equation*}
    It then follows from the Lagrange's Mean Value Theorem that
    \begin{align*}
        I_{1}=&C_{n,s}\int_{B_{\rho}(x)}\frac{u(x)-u(y)+(y-x)\cdot\nabla u(x)}{|x-y|^{n+2s}}dy\\
        \leq&C(n,s)\int_{B_{\rho}(x)}\frac{\|D^{2}u\|_{L^{\infty}(B_{\rho}(x))}\cdot|x-y|^{2}}{|x-y|^{n+2s}}dy\leq C(n,s)\cdot M\cdot\rho^{2-2s}.
    \end{align*}

    \textbf{Estimate of $I_{2}$.} Since $u(y)\geq0$ everywhere, it follows from \eqref{eq. impossible condition} that
    \begin{equation*}
        I_{2}\leq\int_{\mathcal{C}_{20\rho}\setminus B_{\rho}(x)}\frac{C_{n,s}\cdot u(x)}{|x-y|^{n+2s}}dy\leq C\int_{\mathcal{C}_{20\rho}\setminus B_{\rho}(x)}\frac{M\cdot H(x)}{\rho^{n+2s}}dy\leq C(n,s)\cdot M\cdot\rho^{2-2s}.
    \end{equation*}

    \textbf{Estimate of $I_{3}$.} We further decompose $I_{3}$ as
    \begin{equation*}
        I_{3}:=C_{n,s}\int_{\mathcal{C}_{1}\setminus\mathcal{C}_{20\rho}}\frac{u(x)}{|x-y|^{n+2s}}dy-C_{n,s}\int_{\mathcal{C}_{1}\setminus\mathcal{C}_{20\rho}}\frac{u(y)}{|x-y|^{n+2s}}dy=:I_{31}-I_{32}.
    \end{equation*}
    Clearly, it follows from \eqref{eq. impossible condition} that
    \begin{equation*}
        I_{31}\leq C(n,s)\int_{\mathcal{C}_{1}\setminus\mathcal{C}_{20\rho}}\frac{M\cdot H(x)}{|y|^{n+2s}}dy\leq C(n,s)\cdot M\cdot\rho^{2-2s}.
    \end{equation*}
    
    It remains to estimate $I_{32}$. For simplicity, we might assume that $K:=-\ln(20\rho)$ is an integer. Then, the region $\mathcal{C}_{1}\setminus\mathcal{C}_{20\rho}$ is divided into dyadic annuli as follows:
    \begin{equation*}
        \mathcal{C}_{1}\setminus\mathcal{C}_{20\rho}=\bigcup_{j=1}^{K}\mathbb{A}_{j},\quad\mbox{where }\mathbb{A}_{j}:=\mathcal{C}_{e^{1-j}}\setminus\mathcal{C}_{e^{-j}}.
    \end{equation*}
    By \eqref{eq. impossible condition}, we have
    \begin{equation*}
        I_{32}\geq C^{-1}\int_{\bigcup_{j=1}^{K}\mathbb{A}_{j}}\frac{M^{-1}H(y)}{|y|^{n+2s}}dy\geq\frac{C^{-1}}{M}\sum_{j=1}^{K}\int_{\mathbb{A}_{j}}\frac{H(y)}{e^{-j\cdot(n+2s)}}dy\geq\frac{C^{-1}}{M}\sum_{j=1}^{K}e^{-j\cdot(2-2s)}\geq\frac{C^{-1}}{M}.
    \end{equation*}

    \textbf{Estimate of $I_{4}$.} Since $u(y)\geq0$ everywhere, it follows from \eqref{eq. impossible condition} that
    \begin{equation*}
        I_{4}\leq\int_{\mathbb{R}^{n}\setminus\mathcal{C}_{1}}\frac{C_{n,s}\cdot u(x)}{|x-y|^{n+2s}}dy\leq C\int_{\mathbb{R}^{n}\setminus\mathcal{C}_{1}}\frac{M\cdot H(x)}{|y|^{n+2s}}dy\leq C(n,s)\cdot M\cdot\rho^{2}.
    \end{equation*}

    \textbf{Ending statement.} Summarizing all estimates above, we have that
    \begin{equation*}
        (-\Delta)^{s}u(x)\leq-\frac{1}{C(n,s)\cdot M}+C(n,s)\cdot M\cdot\rho^{2-2s}+C(n,s)\cdot M\cdot\rho^{2}.
    \end{equation*}
    When $\rho\leq r$ is sufficiently small, we have completed the proof of Lemma~\ref{lem. what happens ironically?}.
\end{proof}

Now, we are able to prove Theorem~\ref{thm. counterexample}.
\begin{proof}[Proof of Theorem~\ref{thm. counterexample}]
    By Lemma~\ref{lem. what happens ironically?}, we have that $\Delta u\leq-c$ in $B_{\frac{r}{100}}(r\vec{e}_{n})$ for sufficiently small $r$. Therefore, for an arbitrary $L\in\mathbb{R}$, we have that
    \begin{equation*}
        u(r\vec{e}_{n})-L\cdot H(r\vec{e}_{n})\geq\min_{x\in\partial B_{\frac{r}{100}}(r\vec{e}_{n})}\big(u(x)-L\cdot H(x)\big)+cr^{2}.
    \end{equation*}
    Since $H(x)=(n-1)\cdot x_{n}^{2}-|x'|^{2}$ is a quadratic function, we see that
    \begin{equation*}
        \mathop{osc}_{x\in B_{\frac{r}{100}}(r\vec{e}_{n})}\frac{u(x)}{H(x)}\geq c,\quad\mbox{for all sufficiently small }r.
    \end{equation*}
    This violates the assumption \eqref{eq. impossible condition}, and hence the proof of Theorem~\ref{thm. counterexample} is finished.
\end{proof}

\noindent \textbf{Conflict of interest.} The authors do not have any possible conflicts of interest.

\noindent \textbf{Data availability statement.}
Data sharing is not applicable to this article, as no data sets were generated or analyzed during the current study.

\noindent \textbf{AI declaration.} No AI tools have been used in the work or preparation.

\bibliographystyle{abbrv}\bibliography{main}

@article {K72,
    AUTHOR = {J.T. Kemper},
     TITLE = {A boundary {H}arnack principle for {L}ipschitz domains and the
              principle of positive singularities},
   JOURNAL = {Comm. Pure Appl. Math.},
  FJOURNAL = {Communications on Pure and Applied Mathematics},
    VOLUME = {25},
      YEAR = {1972},
     PAGES = {247--255},
      ISSN = {0010-3640,1097-0312},
   MRCLASS = {31B05},
  MRNUMBER = {293114},
MRREVIEWER = {R.\ B.\ Kelman},
       DOI = {10.1002/cpa.3160250303},
       URL = {https://doi.org/10.1002/cpa.3160250303},
}

@article {AS19,
    AUTHOR = {Allen, M. and Shahgholian, H.},
     TITLE = {A new boundary {H}arnack principle (equations with right hand
              side)},
   JOURNAL = {Arch. Ration. Mech. Anal.},
  FJOURNAL = {Archive for Rational Mechanics and Analysis},
    VOLUME = {234},
      YEAR = {2019},
    NUMBER = {3},
     PAGES = {1413--1444},
      ISSN = {0003-9527,1432-0673},
   MRCLASS = {31B05},
  MRNUMBER = {4011700},
MRREVIEWER = {Lavi\ Karp},
       DOI = {10.1007/s00205-019-01415-3},
       URL = {https://doi.org/10.1007/s00205-019-01415-3},
}

@article {FGMS88,
    AUTHOR = {Fabes, E. and Garofalo, N. and Mar\'in-Malave, S. and Salsa,
              S.},
     TITLE = {Fatou theorems for some nonlinear elliptic equations},
   JOURNAL = {Rev. Mat. Iberoamericana},
  FJOURNAL = {Revista Matem\'atica Iberoamericana},
    VOLUME = {4},
      YEAR = {1988},
    NUMBER = {2},
     PAGES = {227--251},
      ISSN = {0213-2230},
   MRCLASS = {35J60 (31B25 31C45)},
  MRNUMBER = {1028741},
MRREVIEWER = {Tero\ Kilpel\"ainen},
       DOI = {10.4171/RMI/73},
       URL = {https://doi.org/10.4171/RMI/73},
}

@article {CFMS81,
    AUTHOR = {Caffarelli, L. and Fabes, E. and Mortola, S. and Salsa, S.},
     TITLE = {Boundary behavior of nonnegative solutions of elliptic
              operators in divergence form},
   JOURNAL = {Indiana Univ. Math. J.},
  FJOURNAL = {Indiana University Mathematics Journal},
    VOLUME = {30},
      YEAR = {1981},
    NUMBER = {4},
     PAGES = {621--640},
      ISSN = {0022-2518,1943-5258},
   MRCLASS = {35J25 (31C05)},
  MRNUMBER = {620271},
MRREVIEWER = {Alano\ Ancona},
       DOI = {10.1512/iumj.1981.30.30049},
       URL = {https://doi.org/10.1512/iumj.1981.30.30049},
}

@article {BB91,
    AUTHOR = {Bass, R. F. and Burdzy, K.},
     TITLE = {A boundary {H}arnack principle in twisted {H}\"{o}lder
              domains},
   JOURNAL = {Ann. of Math. (2)},
  FJOURNAL = {Annals of Mathematics. Second Series},
    VOLUME = {134},
      YEAR = {1991},
    NUMBER = {2},
     PAGES = {253--276},
      ISSN = {0003-486X,1939-8980},
   MRCLASS = {31B25 (31B05 60J60 60J65)},
  MRNUMBER = {1127476},
MRREVIEWER = {Hitoshi\ Arai},
       DOI = {10.2307/2944347},
       URL = {https://doi.org/10.2307/2944347},
}

@article {BB94,
    AUTHOR = {Bass, R. F. and Burdzy, K.},
     TITLE = {The boundary {H}arnack principle for nondivergence form
              elliptic operators},
   JOURNAL = {J. London Math. Soc. (2)},
  FJOURNAL = {Journal of the London Mathematical Society. Second Series},
    VOLUME = {50},
      YEAR = {1994},
    NUMBER = {1},
     PAGES = {157--169},
      ISSN = {0024-6107,1469-7750},
   MRCLASS = {35J15 (35B45)},
  MRNUMBER = {1277760},
MRREVIEWER = {Michelangelo\ Franciosi},
       DOI = {10.1112/jlms/50.1.157},
       URL = {https://doi.org/10.1112/jlms/50.1.157},
}

@article {JK10,
    AUTHOR = {Lewis, John and Nystr\"om, Kaj},
     TITLE = {Boundary behavior and the {M}artin boundary problem for {$p$}
              harmonic functions in {L}ipschitz domains},
   JOURNAL = {Ann. of Math. (2)},
  FJOURNAL = {Annals of Mathematics. Second Series},
    VOLUME = {172},
      YEAR = {2010},
    NUMBER = {3},
     PAGES = {1907--1948},
      ISSN = {0003-486X,1939-8980},
   MRCLASS = {31C05 (31C35 31C45 35B09 35B65 35J67 35J92)},
  MRNUMBER = {2726103},
MRREVIEWER = {Yehuda\ Pinchover},
       DOI = {10.4007/annals.2010.172.1907},
       URL = {https://doi.org/10.4007/annals.2010.172.1907},
}

@article {JK82,
    AUTHOR = {D.S. Jerison and C.E. Kenig},
     TITLE = {Boundary behavior of harmonic functions in nontangentially
              accessible domains},
   JOURNAL = {Adv. in Math.},
  FJOURNAL = {Advances in Mathematics},
    VOLUME = {46},
      YEAR = {1982},
    NUMBER = {1},
     PAGES = {80--147},
      ISSN = {0001-8708},
   MRCLASS = {31B25 (42B25)},
  MRNUMBER = {676988},
MRREVIEWER = {Yves\ Meyer},
       DOI = {10.1016/0001-8708(82)90055-X},
       URL = {https://doi.org/10.1016/0001-8708(82)90055-X},
}

@article {RT21,
    AUTHOR = {X. Ros-Oton and C. Torres-Latorre},
     TITLE = {New boundary {H}arnack inequalities with right hand side},
   JOURNAL = {J. Differential Equations},
  FJOURNAL = {Journal of Differential Equations},
    VOLUME = {288},
      YEAR = {2021},
     PAGES = {204--249},
      ISSN = {0022-0396,1090-2732},
   MRCLASS = {35R35 (35J60)},
  MRNUMBER = {4246154},
MRREVIEWER = {Mariana\ Smit Vega Garcia},
       DOI = {10.1016/j.jde.2021.04.012},
       URL = {https://doi.org/10.1016/j.jde.2021.04.012},
}

@article{DS25,
  author = {De Silva, D. and Savin, O.},
  title = {On the Boundary Harnack Principle for Operators with Different Lower Order Terms},
  journal = {La Matematica},
  year = {2026},
  volume = {5},
  number = {},
  pages = {24},
  doi = {10.1007/s44007-026-00200-5},
  note = {Article number: 24}
}

@article {CKSV12,
    AUTHOR = {Chen, Zhen-Qing and Kim, Panki and Song, Renming and Vondra\v
              cek, Zoran},
     TITLE = {Boundary {H}arnack principle for {$\Delta+\Delta^{\alpha/2}$}},
   JOURNAL = {Trans. Amer. Math. Soc.},
  FJOURNAL = {Transactions of the American Mathematical Society},
    VOLUME = {364},
      YEAR = {2012},
    NUMBER = {8},
     PAGES = {4169--4205},
      ISSN = {0002-9947,1088-6850},
   MRCLASS = {31B25},
  MRNUMBER = {2912450},
MRREVIEWER = {Erkan\ Nane},
       DOI = {10.1090/S0002-9947-2012-05542-5},
       URL = {https://doi.org/10.1090/S0002-9947-2012-05542-5},
}

@article {B97,
    AUTHOR = {Bogdan, Krzysztof},
     TITLE = {The boundary {H}arnack principle for the fractional
              {L}aplacian},
   JOURNAL = {Studia Math.},
  FJOURNAL = {Studia Mathematica},
    VOLUME = {123},
      YEAR = {1997},
    NUMBER = {1},
     PAGES = {43--80},
      ISSN = {0039-3223,1730-6337},
   MRCLASS = {31B25 (31C05 35S99 60J65)},
  MRNUMBER = {1438304},
MRREVIEWER = {Zhong\ Xin\ Zhao},
       DOI = {10.4064/sm-123-1-43-80},
       URL = {https://doi.org/10.4064/sm-123-1-43-80},
}

@article {SVWZ25,
    AUTHOR = {Su, Xifeng and Valdinoci, Enrico and Wei, Yuanhong and Zhang,
              Jiwen},
     TITLE = {On some regularity properties of mixed local and nonlocal
              elliptic equations},
   JOURNAL = {J. Differential Equations},
  FJOURNAL = {Journal of Differential Equations},
    VOLUME = {416},
      YEAR = {2025},
     PAGES = {576--613},
      ISSN = {0022-0396,1090-2732},
   MRCLASS = {35B65 (35J67 35R11)},
  MRNUMBER = {4808805},
MRREVIEWER = {Xuan\ Xuan\ Xi},
       DOI = {10.1016/j.jde.2024.10.003},
       URL = {https://doi.org/10.1016/j.jde.2024.10.003},
}

@article {SVWZ22,
    AUTHOR = {Su, Xifeng and Valdinoci, Enrico and Wei, Yuanhong and Zhang,
              Jiwen},
     TITLE = {Regularity results for solutions of mixed local and nonlocal
              elliptic equations},
   JOURNAL = {Math. Z.},
  FJOURNAL = {Mathematische Zeitschrift},
    VOLUME = {302},
      YEAR = {2022},
    NUMBER = {3},
     PAGES = {1855--1878},
      ISSN = {0025-5874,1432-1823},
   MRCLASS = {35R11 (35B65 35J67)},
  MRNUMBER = {4492518},
       DOI = {10.1007/s00209-022-03132-2},
       URL = {https://doi.org/10.1007/s00209-022-03132-2},
}

@article {GLZ26,
    AUTHOR = {Guo, Yahong and Li, Congming and Zhang, Chilin},
     TITLE = {Boundary regularity theory of the singular
              {L}ane--{E}mden--{F}owler equation in a {L}ipschitz domain},
   JOURNAL = {Math. Ann.},
  FJOURNAL = {Mathematische Annalen},
    VOLUME = {395},
      YEAR = {2026},
    NUMBER = {1},
     PAGES = {26},
      ISSN = {0025-5831,1432-1807},
   MRCLASS = {35},
  MRNUMBER = {5061061},
       DOI = {10.1007/s00208-026-03466-w},
       URL = {https://doi.org/10.1007/s00208-026-03466-w},
}

@book{BV15,
  title={Nonlocal diffusion and applications},
  author={ Bucur, Claudia  and  Valdinoci, Enrico },
  publisher={Springer International Publishing},
  year={2015},
}

@article {DS20,
    AUTHOR = { De Silva, D. and  Savin, O.},
     TITLE = {A short proof of boundary {H}arnack principle},
   JOURNAL = {J. Differential Equations},
  FJOURNAL = {Journal of Differential Equations},
    VOLUME = {269},
      YEAR = {2020},
    NUMBER = {3},
     PAGES = {2419--2429},
      ISSN = {0022-0396,1090-2732},
   MRCLASS = {35J15 (35B65)},
  MRNUMBER = {4093736},
MRREVIEWER = {Sergio\ Polidoro},
       DOI = {10.1016/j.jde.2020.02.004},
       URL = {https://doi.org/10.1016/j.jde.2020.02.004},
}

@article{GK22,
  author = {Garain, Prashanta and Kinnunen, Juha},
  title = {On the regularity theory for mixed local and nonlocal quasilinear elliptic equations},
  journal = {Transactions of the American Mathematical Society},
  volume = {375},
  number = {8},
  pages = {5393--5423},
  year = {2022},
  doi = {10.1090/tran/8621},
  publisher = {American Mathematical Society},
  issn = {0002-9947}
}

@misc{WWZ26,
      title={Pointwise arbitrarily high-order interior estimates for mixed local and nonlocal elliptic equations}, 
      author={Pengyan Wang and Leyun Wu and Chilin Zhang},
      year={2026},
      eprint={2606.08389},
      archivePrefix={arXiv},
      primaryClass={math.AP},
      url={https://arxiv.org/abs/2606.08389}, 
}
\end{document}